\documentclass[a4paper,11pt,reqno]{amsart}
\usepackage{amsmath,amssymb}
\usepackage{mathrsfs}
\usepackage{amsfonts}
\usepackage[dvipsnames]{xcolor}
\usepackage{graphicx}
\usepackage{float}  
\usepackage{cite}
\usepackage{cases}
\usepackage{comment}
\usepackage{indentfirst}
\usepackage{needspace}
\allowdisplaybreaks

\theoremstyle{plain}
\newtheorem{theorem}{Theorem}[section]
\newtheorem{lemma}[theorem]{Lemma}
\newtheorem{proposition}[theorem]{Proposition}
\newtheorem{corollary}[theorem]{Corollary}

\theoremstyle{definition}

\newtheorem{example}[theorem]{Example}

\theoremstyle{remark}

\numberwithin{equation}{section}

\usepackage[textwidth=16.0cm,textheight=21.0cm,centering]{geometry}
\usepackage[colorlinks=true,citecolor=blue,linkcolor=blue]{hyperref}

\begin{document}

\title[On the Neumann problem for the $k$-Hessian equation]
{On the Neumann problem for the $k$-Hessian equation in uniformly convex domains}
\author[Y. Lyu]{Yasheng Lyu}
\address{School of Mathematics and Statistics, Xi'an Jiaotong University, Xi'an, Shaanxi 710049, People's Republic of China}
\email{lvysh21@stu.xjtu.edu.cn}

\date{}

\begin{abstract}
In this paper, we solve the Neumann and Robin problems for the $k$-Hessian equation, $3\leq k\leq n-1$, in bounded uniformly convex $C^{2,1}$ domains $\Omega$ with $C^{1,1}$ boundary values.
For each positive density $f\in C(\overline{\Omega})$, both problems admit $k$-convex solutions that belong to $W^{2,p}(\Omega)$ for every $1<p<\infty$, have Hessian measure $f\,dx$, and satisfy their respective boundary conditions pointwise.
If the square root of the modulus of continuity of $f$ satisfies the Dini condition, both problems admit classical solutions in $C^{2}(\overline{\Omega})$.
If $f\in C^{\alpha}(\overline{\Omega})$ for some $0<\alpha<1$, both problems are solvable in $C^{2,\alpha}(\overline{\Omega})$.
For $3\leq k\leq n-2$ and $1/3<\gamma<1$, counterexamples show that $C^{1,\gamma}(\overline{\Omega})$ solvability can fail for either problem on smooth bounded domains with strictly $(k-1)$-convex boundary, even for $f\equiv1$ and smooth boundary values.
\end{abstract}

\maketitle

\section{Introduction}

In this paper, we study the Neumann and Robin problems for the $k$-Hessian equation
\begin{equation}\label{eqn1.1}
\sigma_{k}(D^{2}u)=f\quad\text{in }\Omega,
\end{equation}
where $\Omega\subset\mathbb{R}^{n}$ is a bounded domain and $2\leq k\leq n$.
For $\lambda=(\lambda_{1},\ldots,\lambda_{n})\in\mathbb{R}^{n}$, the $k$-th elementary symmetric polynomial is
\[
\sigma_{k}(\lambda):=\sum_{1\leq i_{1}<\cdots<i_{k}\leq n}\lambda_{i_{1}}\cdots\lambda_{i_{k}},\quad \forall 1\leq k\leq n.
\]
For a real symmetric matrix $A$ with eigenvalue vector $\lambda(A)$, we write $\sigma_{k}(A)=\sigma_{k}(\lambda(A))$.

The G\aa rding cones are given by
\[
\Gamma_{k}:=\{\lambda\in\mathbb{R}^{n}:\sigma_{i}(\lambda)>0,\ 1\leq i\leq k\},\quad \forall 1\leq k\leq n.
\]
Following Caffarelli-Nirenberg-Spruck \cite{CNS}, a $C^{2}$ function is $k$-admissible if $\lambda(D^{2}u)(x)\in\Gamma_{k}$ at every $x\in\Omega$.
A function $u\in C^{0}(\Omega)$ is $k$-convex if every $C^{2}$ function $\psi$ touching $u$ from above at a point $x\in\Omega$ satisfies $\lambda(D^{2}\psi(x))\in\overline{\Gamma}_{k}$.
For such $u$, equation \eqref{eqn1.1} means
\[
\mu_{k}[u]=f\,dx\quad\text{in }\Omega,
\]
where $\mu_{k}[u]$ is the Hessian measure of Trudinger-Wang \cite{TWHessianI}.
If $u$ is $C^{2}$, then $\mu_{k}[u]=\sigma_{k}(D^{2}u)\,dx$.
For further background, see Wang \cite{WangKHessian}.

Let $\nu$ be the inward unit normal to $\partial\Omega$.
Given $\varphi$ on $\partial\Omega$, the normalized Neumann problem is to find a solution $u$ of \eqref{eqn1.1} and a constant $c$ such that
\begin{equation}\label{eqn1.2}
u_{\nu}=\varphi+c\quad\text{on }\partial\Omega,\quad \int_{\Omega}u=0.
\end{equation}
Given $\Phi$ on $\partial\Omega$ and a constant $a>0$, the Robin problem is to find a solution $u$ of \eqref{eqn1.1} such that
\begin{equation}\label{eqn1.3}
u_{\nu}=au+\Phi\quad\text{on }\partial\Omega.
\end{equation}
Throughout this paper, assume that
\begin{equation}\label{eqn1.4}
0<\lambda\leq f\leq\Lambda<\infty\quad\text{on }\overline{\Omega}.
\end{equation}
With the principal curvatures $\kappa$ taken positive on the unit sphere, the $C^{2}$ boundary $\partial\Omega$ is $k$-convex if $\sigma_{j}(\kappa)\geq0$ for $1\leq j\leq k\leq n-1$ and strictly $k$-convex if each $\sigma_{j}(\kappa)$ is positive.
The domain $\Omega$ is uniformly convex if the principal curvatures of $\partial\Omega$ have a common positive lower bound.

For the Monge-Amp\`ere equation, Lions-Trudinger-Urbas \cite{LTU} solved both problems classically on uniformly convex $C^{3,1}$ domains for positive $C^{1,1}$ density and $C^{2,1}$ boundary values.
For oblique derivative problems, Wang \cite{WangOblique} obtained generalized solutions.
Urbas proved classical solvability in dimension two under structural conditions on the boundary operator \cite{UrbasOblique} and in arbitrary dimension for unit oblique fields sufficiently close to $\nu$ in $C^{1}$ \cite{Urbas1998}.

Jian-Tu \cite{JianTuSchauder} obtained Lipschitz convex solutions of the oblique Robin problem for the Monge-Amp\`ere equation $\det D^{2}u=f$ on convex planar domains and strictly convex domains in higher dimensions.
They assume \eqref{eqn1.4} and prescribe $D_{\beta}u=h(x,u)$ for Lipschitz inward oblique fields $\beta$ and continuous $h$ satisfying $h_{u}\geq b>0$.
On a uniformly convex $C^{2,1}$ planar domain with $\Phi\in C^{1,1}(\partial\Omega)$, their estimates for the Robin condition \eqref{eqn1.3} imply $u\in W^{2,p}(\Omega)$ for every $1<p<\infty$ if $f\in C(\overline{\Omega})$, and $u\in C^{2,\alpha}(\overline{\Omega})$ if $f\in C^{\alpha}(\overline{\Omega})$.
For $n\geq3$, Jian-Tu additionally assume $u|_{\partial\Omega}\in C^{1,1}$ for the $W^{2,p}$ estimate \cite{JT} and, for the $C^{2,\alpha}$ estimate \cite{JianTuSchauder}, a quadratic upper bound for $u$ along $\partial\Omega$ relative to a supporting plane at each boundary point.

For the $k$-Hessian equation on balls, Trudinger \cite{TrudingerBalls} obtained $C^{1,1}$ solutions for $u_{\nu}=a(x)u+\Phi$ with $f,a,\Phi\in C^{1,1}$ and $f,a>0$.
On uniformly convex $C^{4}$ domains with positive $C^{2}$ density and $C^{3}$ boundary values, Ma-Qiu \cite{MQ} solved the Robin problem with $a=1$ and Qiu-Xia \cite{QX} the Neumann problem.
On each fixed $C^{3,1}$ domain $\Omega$ with strictly $(k-1)$-convex boundary, Jiang-Trudinger \cite[Theorem~4.2]{JiangTrudingerII} proved classical Robin solvability for $a\geq K(n,k,\Omega)$, positive $f\in C^{2}(\overline{\Omega})$ and $\Phi\in C^{2}(\partial\Omega)$.
For $k=2$, Hung-Liu-Trudinger \cite[Remark~1.1]{HLT} noted that global $C^{2}$ estimates hold for oblique derivative problems on bounded $1$-convex domains with smooth positive right-hand side $f(x,u,Du)$ and $\sqrt{f}$ convex in the gradient variable.

When $3\leq k\leq n-2$, Example \ref{thm5.1} constructs, for the Neumann problem and for each prescribed Robin coefficient $a>0$, a smooth bounded nonconvex domain $\Omega$ with strictly $(k-1)$-convex boundary and smooth boundary values for which the problem with $f\equiv1$ admits a convex solution in $C^{1,1/3}(\overline{\Omega})$ and no $k$-convex solution in $C^{1,\gamma}(\overline{\Omega})$ for any $1/3<\gamma<1$.
The constants in the estimates below depend on $\Omega$ only through its diameter, a common radius and a uniform $C^{2,1}$ bound for the local graphs of $\partial\Omega$, and a positive lower bound for its principal curvatures.
In the Robin estimates below, $a_{0}>0$ is a fixed upper bound for $a$.
Uniqueness is understood among $k$-convex solutions $u\in C^{1}(\overline{\Omega})$ satisfying the boundary condition pointwise.

\begin{theorem}\label{thm1.1}
Let $2\leq k\leq n$, let $\Omega$ be a bounded uniformly convex $C^{2,1}$ domain, and let $f\in C(\overline{\Omega})$ satisfy \eqref{eqn1.4}.
Then the following conclusions hold.

$(\romannumeral1)$ For each $\varphi\in C^{1,1}(\partial\Omega)$, the normalized Neumann problem \eqref{eqn1.1}--\eqref{eqn1.2} has a unique solution pair $(c,u)$.
For every $1<p<\infty$, $u\in W^{2,p}(\Omega)$ and
\begin{equation}\label{eqn1.5}
|c|+\|u\|_{W^{2,p}(\Omega)}\leq C_{p}.
\end{equation}

$(\romannumeral2)$ For each $a>0$ and $\Phi\in C^{1,1}(\partial\Omega)$, the Robin problem \eqref{eqn1.1}, \eqref{eqn1.3} has a unique solution $u_{a}$.
For every $1<p<\infty$, $u_{a}\in W^{2,p}(\Omega)$ and
\begin{equation}\label{eqn1.6}
\|u_{a}\|_{W^{2,p}(\Omega)}\leq (1+a^{-1})C_{p}\quad (0<a\leq a_{0}).
\end{equation}

Here $C_{p}$ depends only on $n,k,p,\lambda,\Lambda$, $\Omega$, a modulus of continuity of $f$ and the $C^{1,1}(\partial\Omega)$ norm of the prescribed boundary value, with additional dependence on $a_{0}$ in \eqref{eqn1.6}.

Each solution satisfies \eqref{eqn1.1} almost everywhere and its boundary condition pointwise.
\end{theorem}

Example \ref{thm5.2} gives solutions of both problems with unbounded Hessians on the unit ball for a positive continuous density and constant boundary values.
Let $\omega_{f}(r)=\sup\{|f(x)-f(y)|:\ x,y\in\overline{\Omega},\ |x-y|\leq r\}$ and, for a modulus of continuity $\omega$, set
\begin{equation}\label{eqn1.7}
\Psi_{\omega}(\rho):=\int_{0}^{\rho}\frac{\sqrt{\omega(r)}}{r}\,dr,\quad 0<\rho\leq1.
\end{equation}

\begin{theorem}\label{thm1.2}
Let $2\leq k\leq n$, let $\Omega$ be a bounded uniformly convex $C^{2,1}$ domain, and let $f\in C(\overline{\Omega})$ satisfy \eqref{eqn1.4} and $\Psi_{\omega_{f}}(1)<\infty$.
Then the following conclusions hold.

$(\romannumeral1)$ For each $\varphi\in C^{1,1}(\partial\Omega)$, the normalized Neumann problem \eqref{eqn1.1}--\eqref{eqn1.2} has a unique solution pair $(c,u)$ with $u\in C^{2}(\overline{\Omega})$ and
\begin{equation}\label{eqn1.8}
|c|+\|u\|_{C^{2}(\overline{\Omega})}\leq C.
\end{equation}

$(\romannumeral2)$ For each $a>0$ and $\Phi\in C^{1,1}(\partial\Omega)$, the Robin problem \eqref{eqn1.1}, \eqref{eqn1.3} has a unique solution $u_{a}\in C^{2}(\overline{\Omega})$ with
\begin{equation}\label{eqn1.9}
\|u_{a}\|_{C^{2}(\overline{\Omega})}\leq (1+a^{-1})C\quad (0<a\leq a_{0}).
\end{equation}

Here $C$ depends only on $n,k,\lambda,\Lambda$, $\Omega$, the function $\Psi_{\omega_{f}}$ and the $C^{1,1}(\partial\Omega)$ norm of the prescribed boundary value, with additional dependence on $a_{0}$ in \eqref{eqn1.9}.

The Hessians of both classical solutions have moduli of continuity on $\overline{\Omega}$ with the same dependence as $C$.
\end{theorem}

\begin{corollary}\label{thm1.3}
Let $2\leq k\leq n$, let $\Omega$ be a bounded uniformly convex $C^{2,1}$ domain, and let $0<\alpha<1$.
Suppose that $f\in C^{\alpha}(\overline{\Omega})$ satisfies \eqref{eqn1.4}.
Then the following conclusions hold.

$(\romannumeral1)$ For each $\varphi\in C^{1,1}(\partial\Omega)$, the normalized Neumann problem \eqref{eqn1.1}--\eqref{eqn1.2} has a unique solution pair $(c,u)$ with $u\in C^{2,\alpha}(\overline{\Omega})$ and
\begin{equation}\label{eqn1.10}
|c|+\|u\|_{C^{2,\alpha}(\overline{\Omega})}\leq C_{\alpha}.
\end{equation}

$(\romannumeral2)$ For each $a>0$ and $\Phi\in C^{1,1}(\partial\Omega)$, the Robin problem \eqref{eqn1.1}, \eqref{eqn1.3} has a unique solution $u_{a}\in C^{2,\alpha}(\overline{\Omega})$ with
\begin{equation}\label{eqn1.11}
\|u_{a}\|_{C^{2,\alpha}(\overline{\Omega})}\leq (1+a^{-1})C_{\alpha}\quad (0<a\leq a_{0}).
\end{equation}

Here $C_{\alpha}$ depends only on $n,k,\alpha,\lambda,\Lambda$, $\Omega$, $[f]_{C^{\alpha}(\overline{\Omega})}$ and the $C^{1,1}(\partial\Omega)$ norm of the prescribed boundary value, with additional dependence on $a_{0}$ in \eqref{eqn1.11}.
\end{corollary}

The rest of the paper is organized as follows.
Section 2 establishes global $W^{2,p}$ estimates for smooth $k$-admissible solutions.
Section 3 gives the corresponding global $C^{2}$ and $C^{2,\alpha}$ estimates.
Section 4 proves Theorems \ref{thm1.1} and \ref{thm1.2} and Corollary \ref{thm1.3}.
Section 5 constructs the two counterexamples.

\section{Global \texorpdfstring{$W^{2,p}$}{W2,p} estimates}

In this section, $2\leq k\leq n$, $\Omega$ is smooth and uniformly convex, and $\bar u$ denotes the mean of $u$ over $\Omega$.
For a symmetric matrix $A$, we write $A\in\Gamma_{k}$ when $\lambda(A)\in\Gamma_{k}$.
On $\Gamma_{k}$, the operator $G:=\sigma_{k}^{1/k}$ is elliptic, concave and homogeneous of degree one.
For $0\leq a\leq a_{0}$, we write the boundary condition as $B_{a}u=\Phi$, where $B_{a}u:=u_{\nu}-au$ and $\Phi=\varphi+c$ when $a=0$.

\subsection{Uniform gradient bounds}

\begin{lemma}\label{thm2.1}
Let $u\in C^{2}(\overline{\Omega})$ be $k$-admissible with $G(D^{2}u)\leq M$ in $\Omega$.
Then the following estimates hold.

$(\romannumeral1)$ If $u_{\nu}=\varphi+c$ on $\partial\Omega$ with $\varphi\in C^{1,1}(\partial\Omega)$ and $c\in\mathbb{R}$, then
\[
|c|+\|u-\bar{u}\|_{C^{1}(\overline{\Omega})}\leq C.
\]

$(\romannumeral2)$ If $u_{\nu}=au+\Phi$ on $\partial\Omega$ with $0<a\leq a_{0}$ and $\Phi\in C^{1,1}(\partial\Omega)$, then
\[
a\|u\|_{L^{\infty}(\Omega)}+\|u-\bar{u}\|_{C^{1}(\overline{\Omega})}\leq C.
\]

Here $C$ depends only on $n,k,M$, $\Omega$ and the $C^{1,1}(\partial\Omega)$ norm of the prescribed boundary value, with additional dependence on $a_{0}$ in $(\romannumeral2)$.
\end{lemma}

\begin{proof}
Choose $x_{*}\in\Omega$ and $t>0$ with $G(tI)>M$, and put $q(x)=t|x-x_{*}|^{2}/2$.
Since $\Delta u\geq0$, $u$ attains its maximum at some $x_{0}\in\partial\Omega$.
A minimum $y_{0}$ of $u-q$ also lies on $\partial\Omega$, since an interior minimum would give $G(D^{2}u)\geq G(tI)>M$.
For the Neumann problem the inward derivative tests at $x_{0}$ and $y_{0}$ give
\[
\min_{\partial\Omega}(q_{\nu}-\varphi)\leq c\leq-\min_{\partial\Omega}\varphi.
\]
For the Robin problem the same tests give
\[
au(x_{0})\leq-\Phi(x_{0}),\quad au(y_{0})\geq q_{\nu}(y_{0})-\Phi(y_{0}).
\]
Since $u\geq u(y_{0})-\operatorname{osc}_{\Omega}q$, this bounds $a\|u\|_{\infty}$.

Choose $d\in C^{2,1}(\overline{\Omega})$ nonnegative, equal to the distance to $\partial\Omega$ near the boundary and constant farther inside.
Extend $\Phi$ constantly along the inward normals and cut it off away from $\partial\Omega$.
Then $\|d\Phi\|_{C^{1,1}}\leq C$, using the bound for $c$ when $\Phi=\varphi+c$.
The function $w=e^{-ad}u-d\Phi$ satisfies $w_{\nu}=0$ on $\partial\Omega$, and the bound for $a|u|$ gives
\[
|Du|+|D^{2}(e^{-ad}u)-e^{-ad}D^{2}u|\leq C(1+|Dw|).
\]
Following the two-point maximum argument of Ishii-Lions \cite[proof of Theorem~VII.2]{IL}, set $D=\operatorname{diam}\Omega$, $\omega(0)=0$ and $\omega'(r)=A\exp(-b\sqrt{r})$ on $(0,D]$.
At a positive maximum $(x,y)$ of $w(x)-w(y)-\omega(|x-y|)$ on $\overline{\Omega}\times\overline{\Omega}$, we have $x\neq y$.
Both points lie in $\Omega$, since strict convexity and $w_{\nu}=0$ give a positive inward derivative at a boundary maximum in either variable.
Set
\[
r=|x-y|,\quad e=(x-y)/r,\quad p=\omega'(r),\quad s=-\omega''(r).
\]
Then $Dw(x)=Dw(y)=pe$, and the Hessian of $\omega(|x-y|)$ with respect to $x-y$ is
\[
J=\frac{p}{r}(I-e\otimes e)-s\,e\otimes e.
\]

Write $X=e^{-ad(x)}D^{2}u(x)$ and $Y=e^{-ad(y)}D^{2}u(y)$.
For a unit vector $v$, set $E_{v}=v\otimes v$ and $R_{v}=I-2E_{v}$.
Taking symmetric second differences in the direction $(R_{v}\xi,\xi)$ at the maximum and using the $C^{1,1}$ bound for $d\Phi$ gives
\[
Y\geq R_{v} X R_{v}-4(v^{T}Jv)E_{v}-C(1+p)I.
\]
Choose an orthonormal basis $e_{1},\ldots,e_{n-1}$ of $e^{\perp}$ and set
\[
\theta=\frac{s}{2(s+p/r)},\quad v_{j,\pm}=\sqrt{1-\theta}\,e\pm\sqrt{\theta}\,e_{j}.
\]
For these vectors $v^{T}Jv=-s/2$, and the average of $E_{v}$ is
\[
(1-\theta)e\otimes e+\frac{\theta}{n-1}(I-e\otimes e)\geq\frac{\theta}{n-1}I.
\]
Averaging the matrix inequality gives
\[
Y\geq H+\left(\frac{s^{2}}{(n-1)(s+p/r)}-C(1+p)\right)I,
\]
where the average $H$ of $R_{v}XR_{v}$ belongs to $\Gamma_{k}$ by orthogonal invariance and convexity.
Since
\[
\frac{s^{2}}{s+p/r}=\frac{b^{2}p}{4+2b\sqrt{r}},
\]
we may first choose $b$ so that $b^{2}/[(n-1)(4+2b\sqrt{D})]>C+1$, then choose $A$ so that $Ae^{-b\sqrt{D}}>C+M/G(I)$.
Consequently $Y\geq H+(M/G(I))I$.
By ellipticity and superadditivity, $G(Y)\geq G(H)+M>M$, contrary to $G(Y)=e^{-ad(y)}G(D^{2}u(y))\leq M$.

Thus $|w(x)-w(y)|\leq A|x-y|$, so $|Du|\leq C(1+A)$.
Convexity of $\Omega$ gives $\|u-\bar{u}\|_{\infty}\leq D\|Du\|_{\infty}$.
\end{proof}

\subsection{Comparison solutions}

Writing $|A|$ for the Frobenius norm, we have $2\sigma_{2}(A)=(\operatorname{tr}A)^{2}-|A|^{2}$ and hence
\begin{equation}\label{eqn2.1}
|A|\leq\operatorname{tr}A\quad(A\in\Gamma_{k},\ 2\leq k\leq n).
\end{equation}
Set $F(A):=\log\sigma_{k}(A)$.
For $A\in\Gamma_{k}$ and symmetric $H$, write
\[
\sigma_{k}(A+tH)=\sigma_{k}(A)\prod_{i=1}^{k}(1+t\mu_{i}).
\]
The $\mu_i$ are real by G\aa rding's hyperbolicity theorem \cite[Theorem~2]{G}, and
\begin{equation}\label{eqn2.2}
N_{A}(H)^{2}:=-D^{2}F(A)[H,H]=\sum_{i=1}^{k}\mu_{i}^{2},\quad \max\{|H|,|\operatorname{tr}H|\}\leq N_{A}(H)\operatorname{tr} A.
\end{equation}
For $t>N_{A}(H)$, the factorization gives $\sigma_{k}(A+sH/t)>0$ for $|s|\leq1$, so the segment lies in $\Gamma_{k}$.
The triangle inequality and \eqref{eqn2.1} imply
\[
2|H|/t\leq |A+H/t|+|A-H/t|\leq 2\operatorname{tr}A.
\]
Positivity of both traces gives $|\operatorname{tr}H|\leq t\operatorname{tr}A$.
Let $t\downarrow N_{A}(H)$ to obtain \eqref{eqn2.2}.

For $P\geq1$ and $b\in C^{2}(\overline{\Omega})$, consider the equation
\begin{equation}\label{eqn2.3}
F(D^{2}v)=b+v\quad\text{on }\{x\in\Omega:\Delta v(x)>2P\}.
\end{equation}

\begin{lemma}\label{thm2.2}
Let $v\in C^{\infty}(\overline{\Omega})$ be a $k$-admissible solution of \eqref{eqn2.3} satisfying $B_{a}v=\Phi$ on $\partial\Omega$, where $0\leq a\leq a_{0}$ and $\Phi\in C^{1,1}(\partial\Omega)$.
Suppose that $G(D^{2}v)\leq M_{0}$ in $\Omega$ and $\|v\|_{C^{1}(\overline{\Omega})}\leq K$.
Then
\[
\sup_{\Omega}\Delta v\leq LP+C_{b},
\]
where $L$ depends only on $n,k,K,M_{0},a_{0}$, $\Omega$ and $\|\Phi\|_{C^{1,1}(\partial\Omega)}$, and $C_{b}$ depends in addition on $\|b\|_{C^{2}(\overline{\Omega})}$.
\end{lemma}

\begin{proof}
\emph{Reduction to the double normal derivative.}
Set
\[
T=\max\{0,\sup_{\partial\Omega}v_{\nu\nu}\},\quad K_{b}=1+\|b\|_{C^{2}(\overline{\Omega})}.
\]
Write $\mathcal{L}=F^{ij}(D^{2}v)\partial_{ij}$ for the linearization of $F$ at $D^{2}v$.
On $\{\Delta v>2P\}$, differentiating \eqref{eqn2.3} and using concavity gives, for every fixed unit vector $e$,
\[
\mathcal{L}v_{i}=b_{i}+v_{i},\quad \mathcal{L} v_{ee}\geq b_{ee}+v_{ee}.
\]
At an interior maximum of $v_{ee}$ we have $v_{ee}\leq K_{b}$ if $\Delta v>2P$, and $v_{ee}\leq2P$ by \eqref{eqn2.1} otherwise.
For each unit tangent $\tau$ to $\partial\Omega$, differentiating the boundary condition gives
\[
v_{\tau\nu}=D_{\tau}\Phi+aD_{\tau}v-Dv\cdot D_{\tau}\nu=O(1).
\]

Let $\kappa_{0}>0$ be the lower bound for the principal curvatures and choose $m>0$ with $2mK\leq\kappa_{0}/2$.
Following the tangential boundary argument of Lions-Trudinger-Urbas \cite[(3.13)--(3.18)]{LTU} and Ma-Qiu \cite[Lemma~13]{MQ}, fix $x_{0}\in\partial\Omega$ and a unit tangent $\xi$ at $x_{0}$.
Keep $\xi$ fixed, extend $\nu$ constantly along the normals near $x_{0}$, and write
\[
p_{0}=Dv(x_{0}),\quad h_{0}=v_{\xi\nu}(x_{0}),\quad d=D(\xi\cdot\nu)(x_{0}),\quad r=|x-x_{0}|.
\]
At $x\in\partial\Omega$ let $\zeta=\xi\cdot\nu(x)$ and $\xi^{\top}=\xi-\zeta\nu(x)$.
Taylor expansion of $\xi\cdot\nu$ and tangential differentiation of the boundary condition give
\[
\zeta=d\cdot(x-x_{0})+O(r^{2}),\quad v_{\xi^{\top}\nu}(x)=h_{0}+O(r+|Dv(x)-p_{0}|).
\]
The constants are uniform by the $C^{1,1}$ bounds for $\nu$ and $\Phi$ near $x_{0}$ and the positive lower bound for $r$ outside the coordinate neighborhood.
Thus Young's inequality gives a constant $D$, independent of $(x_{0},\xi)$, $b$ and $P$, such that
\[
2\zeta v_{\xi^{\top}\nu}\leq 2h_{0}d\cdot(x-x_{0})+D r^{2}+m|Dv-p_{0}|^{2}.
\]

Fix $x_{*}\in\Omega$ and set $g_{*}=m|Dv|^{2}+D|x-x_{*}|^{2}$.
Choose $(x_{0},\xi)$ attaining the maximum $M_{T}$ of $v_{\tau\tau}+g_{*}$ over all unit tangents to $\partial\Omega$.
If $M_{T}\leq T+\sup_{\partial\Omega}g_{*}$, then $M_{T}\leq T+C$.
Otherwise $v_{\nu\nu}+g_{*}\leq M_{T}$ on $\partial\Omega$.
Since $|\xi^{\top}|^{2}+\zeta^{2}=1$, we have $v_{\xi^{\top}\xi^{\top}}+\zeta^{2}v_{\nu\nu}+g_{*}\leq M_{T}$ there.
The preceding bound for the mixed term gives $V\leq M_{T}$ on $\partial\Omega$, with equality at $x_{0}$, where
\[
V=v_{\xi\xi}+g_{*}-m|Dv-p_{0}|^{2}-2h_{0}d\cdot(x-x_{0})-D|x-x_{0}|^{2}.
\]
Expanding the squares gives $V=v_{\xi\xi}+2mp_{0}\cdot Dv+\ell(x)$ with $\ell$ affine.
Hence $|V-v_{\xi\xi}|\leq C$, and $\mathcal{L}V\geq v_{\xi\xi}-CK_{b}$ on $\{\Delta v>2P\}$.
Every interior maximum of $V$ is therefore bounded by $C(P+K_{b})$.
If $M_{T}$ exceeds this bound, then $\partial_{\nu} V(x_{0})\leq0$.

Choose coordinates with $x_{0}=0$, $e_{n}=\nu(0)$ and $e_{1}=\xi$, and write $x_{n}=\rho(x')$ on $\partial\Omega$ near $0$, with $D\rho(0)=0$.
Since $v_{\xi\xi}(0)$ is maximal among unit tangential directions, $v_{1\alpha}(0)=0$ for $1<\alpha<n$.
With $\nu=(-D\rho,1)/(1+|D\rho|^{2})^{1/2}$, differentiating the boundary condition twice along the graph in $x_{1}$ gives, at $0$,
\[
v_{11n}+\rho_{11}v_{nn}-2\sum_{\alpha<n}\rho_{1\alpha}v_{1\alpha}=av_{11}+O(1).
\]
The error is uniform for $0\leq a\leq a_{0}$ by the $C^{2,1}$ bound for $\rho$, the $C^{1,1}$ bound for $\Phi$ and the $C^{1}$ bound for $v$.
Thus, with $\kappa_{\xi}=\rho_{11}(0)\geq\kappa_{0}$,
\[
v_{\xi\xi\nu}=(a+2\kappa_{\xi})v_{\xi\xi}-\kappa_{\xi} v_{\nu\nu}+O(1).
\]
The mixed derivative bound and the inward derivative test give
\[
(a+2\kappa_{\xi})v_{\xi\xi}(x_{0}) \leq (\kappa_{\xi}-2m v_{\nu})v_{\nu\nu}(x_{0})+C\leq CT+C,
\]
since $\kappa_{\xi}-2mv_{\nu}\geq\kappa_{0}/2$ and $v_{\nu\nu}\leq T$.
We obtain $M_{T}\leq C(T+P+K_{b})$.
Decomposing a unit direction into its tangential and normal components gives the same bound for the largest eigenvalue of $D^{2}v$ on $\partial\Omega$.
The interior maximum estimate for $v_{ee}$ and \eqref{eqn2.1} now give
\begin{equation}\label{eqn2.4}
\sup_{\Omega}|D^{2}v|\leq C_{0} M,\quad M=T+P+K_{b},
\end{equation}
with $C_{0}$ independent of $P$ and of the derivatives of $b$.

\emph{The normal barrier.}
Near $\partial\Omega$, set $h(x)=\operatorname{dist}(x,\partial\Omega)$ and $N=Dh$, so that $N=\nu$ on $\partial\Omega$ and $D_{N}N=0$ in the boundary strip.
Uniform convexity gives $D^{2}h\leq-\kappa(I-N\otimes N)$ for $0<h<d_{0}$, with $d_{0},\kappa>0$ depending only on $\Omega$.
Extend $\Phi$ constantly along the normals and, following Ma-Qiu \cite[Lemmas~15 and~16]{MQ}, set
\[
Z=Dv\cdot N-av-\Phi,\quad \mathcal{P}=J\big(h-\tfrac{1}{2}\beta h^{2}\big)-Z,\quad J=A+M/2.
\]
Take $\beta\geq\max\{1,\kappa\}$ large enough that $1/(2\beta)<d_{0}$.
For $0\leq h\leq1/(2\beta)$, we have
\[
\frac{1}{2}\leq1-\beta h\leq1,\quad D^{2}\!\left(h-\frac{\beta h^{2}}{2}\right)\leq-\frac{\kappa}{2}I-\frac{\beta}{2}N\otimes N.
\]
At a critical point of $\mathcal{P}$, $D^{2}v\,N=J(1-\beta h)N+O(1)$ by the $C^{1}$ bounds.
Thus \eqref{eqn2.1} gives $\Delta v\geq J/2-C>2P$ for $A\geq5P+C'$ with $C'$ sufficiently large.
Using $\mathcal{L}v_{i}=b_{i}+v_{i}$ at this point and diagonalizing $D^{2}v$, we obtain
\begin{equation}\label{eqn2.5}
\mathcal{L}\mathcal{P}\leq -2\sum_{i}F^{ii}\lambda_{i} h_{ii} -\tfrac{1}{2} J(\kappa\mathcal{T}+\beta H)+\mathcal{R},\quad |\mathcal{R}|\leq C(1+\|Db\|_{\infty})+C\mathcal{T},
\end{equation}
where $\mathcal{T}=\sum_{i}F^{ii}$ and $H=F^{ij}N_{i}N_{j}$.
Indeed the remainder in $-\mathcal{L}Z$ is
\[
-N\cdot(Db+Dv)-Dv\cdot\mathcal{L} N+ak+\mathcal{L}\Phi.
\]

For $\lambda_{1}\geq\cdots\geq\lambda_{n}$, we claim that
\begin{equation}\label{eqn2.6}
\sum_{i} F^{ii}\lambda_{i}^{2}\leq C\lambda_{1}^{2} F^{11}.
\end{equation}
Omitting the indicated entries of $\lambda$, put $\mu=\lambda|1$, $q=\sigma_{k-1}(\mu)$ and $q_{i}=\sigma_{k-2}(\lambda|1i)$ for $i>1$.
Ellipticity of $\sigma_{j}$ on $\Gamma_{j}$, first for $j\leq k$ and then for $j\leq k-1$ on $\mu\in\Gamma_{k-1}$, gives $q,q_{i}>0$ (with $q_{i}=1$ for $k=2$).
Since $\sigma_{k}(\lambda)=\lambda_{1}q+\sigma_{k}(\mu)>0$, with $\sigma_{n}(\mu)=0$ when $k=n$, Euler's identities give
\[
\sum_{i>1}\lambda_{i}^{2}q_{i}=\sigma_{1}(\mu)q-k\sigma_{k}(\mu)\leq(n+k-1)\lambda_{1}q.
\]
Since $\sigma_{k-1}(\lambda|i)=q+(\lambda_{1}-\lambda_{i})q_{i}$ and $|\lambda|\leq n\lambda_{1}$, it follows that
\[
\sum_{i}\sigma_{k-1}(\lambda|i)\lambda_{i}^{2} \leq q|\lambda|^{2}+(n+1)\lambda_{1}\sum_{i>1}\lambda_{i}^{2}q_{i} \leq C\lambda_{1}^{2}q,
\]
which proves \eqref{eqn2.6} after division by $\sigma_{k}(\lambda)$.

As $F^{ii}\geq F^{11}$, $H\geq F^{11}$.
Weighted Cauchy-Schwarz and \eqref{eqn2.4}, \eqref{eqn2.6} bound the first term in \eqref{eqn2.5} by $CM\sqrt{\mathcal{T} H}$.
Since $M\leq2J$, Young's inequality bounds this by $J(\kappa\mathcal{T}+\beta H)/4$ for $\beta$ sufficiently large, independently of $P$ and $b$.
Concavity and homogeneity give $DG(D^{2}v)[I]\geq G(I)$, so $\mathcal{T}\geq kG(I)/M_{0}$.
Taking $A=5P+C_{b}'$ with $C_{b}'$ large absorbs $\mathcal{R}$ and gives $\mathcal{P}\geq0$ on $\{h=1/(2\beta)\}$ since $Z$ is bounded and $h-\beta h^{2}/2>0$ there.
The barrier vanishes on $\partial\Omega$ and has $\mathcal{L}\mathcal{P}<0$ at any interior critical point, hence $\mathcal{P}\geq0$.
On $\partial\Omega$, $\mathcal{P}_{\nu}\geq0$ gives $v_{\nu\nu}-av_{\nu}\leq J$ and hence $T\leq5P+C_{b}'+M/2+C$.
Substituting $M=T+P+K_{b}$ and using \eqref{eqn2.4} proves the lemma.
\end{proof}

Fix a smooth nondecreasing cutoff $\chi$ equal to zero on $(-\infty,1]$ and one on $[2,\infty)$.

Set $\widehat{\ell}=\log f-u$ and $r=\widehat{\ell}-b$.
Following Chen-Zhou-Zhu \cite[Theorem~3.1]{CZZ} and Lyu \cite[Proposition~2.4]{LyuKGlobal}, consider the comparison problem
\begin{equation}\label{eqn2.7}
F(D^{2}v)-v=\widehat{\ell}-r\chi(\Delta v/P)\quad\text{in }\Omega,\quad B_{a}v=\Phi\quad\text{on }\partial\Omega.
\end{equation}

\begin{lemma}\label{thm2.3}
Let $u\in C^{\infty}(\overline{\Omega})$ be a $k$-admissible solution of \eqref{eqn1.1} with $f\in C(\overline{\Omega})$ satisfying \eqref{eqn1.4}.
Assume that $B_{a}u=\Phi$ on $\partial\Omega$, where $0\leq a\leq a_{0}$ and $\Phi\in C^{1,1}(\partial\Omega)$.
Write $\delta_{0}=(1+4\|\chi''\|_{\infty})^{-1}$ and suppose that $b\in C^{\infty}(\overline{\Omega})$ and $0\leq r\leq\delta$ for some $0<\delta\leq\delta_{0}$.
Then for each $P\geq1$ there exists a unique smooth $k$-admissible solution $v_{P}$ of \eqref{eqn2.7}.
It satisfies $0\leq v_{P}-u\leq\delta$ on $\overline{\Omega}$ and
\[
\sup_{\Omega}\Delta v_{P}\leq LP\quad(P\geq P_{b}).
\]
The constant $L\geq1$ depends only on $n,k,\lambda,\Lambda,a_{0}$, $\Omega$, $\|u\|_{C^{1}(\overline{\Omega})}$, $\|\Phi\|_{C^{1,1}(\partial\Omega)}$ and $\chi$.
The threshold $P_{b}\geq1$ may also depend on $\|b\|_{C^{2}(\overline{\Omega})}$.
\end{lemma}

\begin{proof}
Since $f=\sigma_{k}(D^{2}u)>0$ and $\Phi=B_{a}u$, the functions $\widehat{\ell}$, $r$ and the boundary value $\Phi$ are smooth.
In \eqref{eqn2.7} replace $r$ by $tr$, $0\leq t\leq1$, so that $u$ solves the problem at $t=0$.
Let $v$ be a smooth $k$-admissible solution at $t$.
Linearizing $F$ between $D^{2}v$ and $D^{2}u$ gives a positive definite coefficient matrix $D(x)$ such that
\[
D^{ij}(v-u)_{ij}-(v-u)=-t\,r\chi(\Delta v/P),\quad B_{a}(v-u)=0.
\]
For fixed $v$, positivity of the densities and convexity of $\Gamma_{k}$ keep the segments joining the two Hessians in a compact subset of $\Gamma_{k}$, so the linearization is uniformly elliptic.
Comparison with $0$ and $\delta$ by the maximum principle and the boundary point lemma gives $0\leq v-u\leq\delta$, including when $a=0$.
Hence $|F(D^{2}v)-\log f|\leq\delta\leq1$ and $\lambda^{1/k}e^{-1/k}\leq G(D^{2}v)\leq\Lambda^{1/k}e^{1/k}$.
Lemma \ref{thm2.1} bounds $Dv$.
On $\{\Delta v>2P\}$ the equation reads $F(D^{2}v)=v+(1-t)\widehat{\ell}+tb$.
Since $(1-t)\widehat{\ell}+tb$ is bounded in $C^{2}$ uniformly in $t$, Lemma \ref{thm2.2} bounds the Hessian along the path.
At $t=1$ the bound is $\Delta v\leq L_{0}P+C_{b}$, with $L_{0}$ independent of $\|b\|_{C^{2}}$.
Take $L=L_{0}+1$ and $P_{b}=\max\{1,C_{b}\}$.

The matrix derivative of the operator along the path is $DF(A)+t\,r(x)\chi'(\operatorname{tr}A/P)I/P>0$, and its zeroth-order coefficient is $-1$.
On $P\leq\operatorname{tr}A\leq2P$, \eqref{eqn2.2} gives $(\operatorname{tr}H/P)^{2}\leq4N_{A}(H)^{2}$ for every symmetric $H$, as in Lyu \cite[proof of Proposition~A.1]{LyuKInterior}.
The second derivative of the cutoff term is therefore at most $4\delta\|\chi''\|_{\infty} N_{A}(H)^{2}$ there and vanishes elsewhere.
Since $D^{2}F(A)[H,H]=-N_{A}(H)^{2}$, the stated choice of $\delta_{0}$ gives concavity on $\Gamma_{k}$.

For fixed $P$, the Hessian and density bounds place all Hessians in a convex set $\{A\in\Gamma_{k}:|A|<R,\ G(A)>\tau\}$ with $R<\infty$, $\tau>0$ and closure in $\Gamma_{k}$.
On this set the operator is uniformly elliptic and concave, and $B_{a}$ is uniformly oblique.
The boundary estimate of Trudinger \cite[Theorem~6]{TrudingerClassical} gives $\|v\|_{C^{2,\gamma}}\leq C$, with $C$ and $\gamma$ uniform in $t$ for fixed $P$ and fixed smooth functions.

For $0<\gamma'<\gamma$ and $a>0$, the linearized problem with boundary operator $B_{a}$ is invertible from $C^{2,\gamma'}$ onto $C^{\gamma'}\times C^{1,\gamma'}$ by Gilbarg-Trudinger \cite[Theorem~6.31]{GT}.
For $a=0$, the maximum principle and the boundary point lemma give a trivial kernel, so the Fredholm alternative in Gilbarg-Trudinger \cite[p.~130]{GT} gives the same conclusion.
The implicit function theorem gives a local $C^{2,\gamma'}$ branch.
In boundary normal coordinates $B_{a}$ has constant coefficients, so linear oblique Schauder estimates apply to tangential difference quotients.
Ellipticity determines the double normal derivative, and iteration gives smoothness.
Compactness in $C^{2,\gamma'}$, the positive lower bound for $G(D^{2}v)$ and the same regularity argument give closedness.
Uniqueness follows by linearizing between two solutions and applying the maximum principle to their difference.
\end{proof}

To choose $b$ in Lemma \ref{thm2.3}, extend $\widehat{\ell}$ by composition with the nearest point projection onto $\overline{\Omega}$.
This projection is $1$-Lipschitz, and $\omega_{\widehat{\ell}}(r)\leq\lambda^{-1}\omega_{f}(r)+r\|Du\|_{\infty}$.
Mollify the extension with uniform error at most $\delta/4$ and subtract $\delta/2$.
The resulting $b$ satisfies $0\leq\widehat{\ell}-b\leq\delta$, with $\|b\|_{C^{2}}$ bounded in terms of $\delta$, $\|u\|_{C^{1}}$, $\lambda,\Lambda$, $n$ and a modulus of continuity of $f$.

\subsection{\texorpdfstring{$L^{p}$}{Lp} estimates for the Laplacian}

\begin{proposition}\label{thm2.4}
Let $u\in C^{\infty}(\overline{\Omega})$ be a $k$-admissible solution of \eqref{eqn1.1} with $f\in C(\overline{\Omega})$ satisfying \eqref{eqn1.4}.
For every $1<p<\infty$, the following estimates hold.

$(\romannumeral1)$ If $u_{\nu}=\varphi+c$ on $\partial\Omega$ with $\varphi\in C^{1,1}(\partial\Omega)$ and $c\in\mathbb{R}$, then
\[
|c|+\|u-\bar{u}\|_{W^{2,p}(\Omega)}\leq C_{p}.
\]

$(\romannumeral2)$ If $u_{\nu}=au+\Phi$ on $\partial\Omega$ with $0<a\leq a_{0}$ and $\Phi\in C^{1,1}(\partial\Omega)$, then
\[
a|\bar{u}|+\|u-\bar{u}\|_{W^{2,p}(\Omega)}\leq C_{p}.
\]

Here $C_{p}$ depends only on $n,k,p,\lambda,\Lambda$, $\Omega$, a modulus of continuity of $f$ and the $C^{1,1}(\partial\Omega)$ norm of the prescribed boundary value, with additional dependence on $a_{0}$ in $(\romannumeral2)$.
\end{proposition}

\begin{proof}
In the Neumann case take $a_{0}=1$ in the comparison lemmas.
Lemma \ref{thm2.1} bounds $|c|$ in $(\romannumeral1)$ and $a|\bar{u}|$ in $(\romannumeral2)$.
Replacing $(u,\Phi)$ by $(u-\bar{u},\Phi+a\bar{u})$ preserves $B_{a}u=\Phi$ and gives $\|u\|_{C^{1}(\overline{\Omega})}+\|\Phi\|_{C^{1,1}(\partial\Omega)}\leq C$ in the new notation.
Fix $p>1$, set $s=\max\{p,k-1\}$, and write $A=D^{2}u$, $S=\Delta u$, $T=D\sigma_{k}(A)$ and $\mathcal{L}z=T^{ij}z_{ij}$.
For the comparison solution $v_{P}$ of Lemma \ref{thm2.3}, put $B=D^{2}v_{P}$ and $w_{P}=v_{P}-u\geq0$.
Following Lyu \cite[Section~2.4 in both papers]{LyuSigma2Global,LyuKGlobal}, set
\[
e_{P}=D\sigma_{k}(A)[B-A]-f\big(F(B)-F(A)\big).
\]
By \eqref{eqn2.7},
\begin{equation}\label{eqn2.8}
e_{P}=(\mathcal{L}-f)w_{P}+fr\chi(\Delta v_{P}/P),\quad B_{a}w_{P}=0.
\end{equation}
By \eqref{eqn2.2}, $F-\log\operatorname{tr}$ is concave on $\Gamma_{k}$, so
\[
e_{P}\geq f(\tau-1-\log\tau),\quad \tau=\Delta v_{P}/S.
\]
Since $f\geq\lambda$, on $\{e_{P}\leq1\}$ we have $C_{0}^{-1}S\leq\Delta v_{P}\leq C_{0}S$ for some $C_{0}=C_{0}(\lambda)>1$.
For $P\geq P_{b}$ we have $\Delta v_{P}\leq LP$, so with $C_{1}=C_{0}L$ and $C_{2}=C_{0}$,
\[
\chi(S/(C_{1}P))\leq e_{P},\quad \chi(\Delta v_{P}/P)\leq\chi(C_{2}S/P)+e_{P}.
\]
On $\{e_{P}\leq1\}$ this follows from $S\leq C_{1}P$ and monotonicity of $\chi$, and on $\{e_{P}>1\}$ from $0\leq\chi\leq1$.
Since $0\leq fr\leq\theta:=\Lambda\delta$, \eqref{eqn2.8} gives, for $\theta<1$,
\begin{equation}\label{eqn2.9}
(1-\theta)\chi(S/(C_{1}P)) \leq(\mathcal{L}-f)w_{P}+\theta\chi(C_{2}S/P).
\end{equation}

Choose $q>2s$ and $K_{*}=\max\{2,C_{1}C_{2}\}$.
Since $C_{1},C_{2}$ are independent of $\delta$ and $b$, we may choose $0<\delta\leq\delta_{0}$ so that $\gamma:=(1-\theta)K_{*}^{-q}-\theta>0$, then choose $b$ as above.
For $P_{j}=P_{b}K_{*}^{j}$, $j\geq0$, put
\[
\chi_{j}=\chi(C_{2}S/P_{j}),\quad H=\sum_{j\geq0}P_{j}^{q}\chi_{j},\quad W=\sum_{j\geq0}P_{j}^{q} w_{P_{j}}.
\]
Both sums terminate since $\chi_{j}=0$ for $P_{j}\geq C_{2}\|S\|_{\infty}$ and, by uniqueness in \eqref{eqn2.7}, $v_{P_{j}}=u$ for $P_{j}\geq\|S\|_{\infty}$.
Since $\chi_{j+1}\leq\chi(S/(C_{1}P_{j}))$, multiplying \eqref{eqn2.9} by $P_{j}^{q}$ and summing gives
\[
(\mathcal{L}-f)W\geq \gamma H-(1-\theta)K_{*}^{-q}P_{b}^{q}\chi_{0}.
\]
If $C_{2}S/2\geq P_{b}$, choose the largest $j$ for which $P_{j}\leq C_{2}S/2$.
Then $\chi_{j}=1$ and $P_{j}\geq C_{2}S/(2K_{*})$.
Hence $(\mathcal{L}-f)W\geq c_{q} S^{q}-C_{q}P_{b}^{q}$ throughout $\Omega$ for some $c_{q}>0$.
Set $D_{q}=C_{q}P_{b}^{q}/\lambda$ and $Z=D_{q}-W$.
Then
\[
(f-\mathcal{L})Z\geq c_{q} S^{q},\quad B_{a} Z=-aD_{q}\leq0.
\]
The maximum principle gives $Z\geq0$ and $W\geq0$ gives $Z\leq D_{q}$.

Choose $\rho\in C^{2}(\overline{\Omega})$ positive in $\Omega$, equal to $d(x)=\operatorname{dist}(x,\partial\Omega)$ for $d(x)<d_{0}$ and constant farther inside, with $\|\rho\|_{C^{2}}$ controlled by $\Omega$.
Expanding the principal minors and commuting derivatives gives $\partial_{i}T^{ij}=0$.
Since $\rho=0$ and $\rho_{\nu}>0$ on the boundary, two integrations by parts yield
\begin{align}\label{eqn2.10}
c_{q}\int_{\Omega}\rho S^{q} &\leq \int_{\Omega} Z(f\rho-\mathcal{L}\rho) -\int_{\partial\Omega}Z\rho_{\nu} T^{ij}\nu_{i}\nu_{j} \nonumber\\
&\leq C_{q}\left(1+\int_{\Omega} S^{k-1}\right).
\end{align}
Here the boundary term is nonpositive and $\operatorname{tr}T=(n-k+1)\sigma_{k-1}(A)\leq CS^{k-1}$.
Young's inequality gives $S^{s}\leq\epsilon\rho S^{q}+C_{\epsilon}\rho^{-s/(q-s)}$.
Since $q>2s$, integration in the normal direction gives
\[
\int_{\{d<d_{0}\}}\rho^{-s/(q-s)}\leq C\int_{0}^{d_{0}}t^{-s/(q-s)}\,dt<\infty.
\]
Integrating Young's inequality and using \eqref{eqn2.10} and $S^{k-1}\leq1+S^{s}$, we absorb the term in $\int_{\Omega}S^{s}$ by choosing $\epsilon$ small.
Thus $\|D^{2}u\|_{L^{p}(\Omega)}\leq\|\Delta u\|_{L^{p}(\Omega)}\leq C_{p}$ by \eqref{eqn2.1}.
\end{proof}

\section{Global \texorpdfstring{$C^{2}$}{C2} estimates}

\begin{proposition}\label{thm3.1}
Let $2\leq k\leq n$, let $\Omega$ be a smooth bounded domain, and let $u\in C^{\infty}(\overline{\Omega})$ be a $k$-admissible solution of \eqref{eqn1.1} with $f$ satisfying \eqref{eqn1.4}.
Assume that $u_{\nu}=au+\Phi$ on $\partial\Omega$, where $0\leq a\leq a_{0}$ and $\Phi\in C^{1,\mu}(\partial\Omega)$ for some $0<\mu\leq1$.
Suppose that $\|u\|_{C^{1,\beta}(\overline{\Omega})}\leq K$, where
\[
\max\{1-1/k,\,1-\mu/(k-1)\}<\beta<1.
\]

Then the following conclusions hold.

\Needspace{5\baselineskip}
$(\romannumeral1)$ If $\omega_{f}\leq\omega$ for a modulus of continuity $\omega$ with $\Psi_{\omega}(1)<\infty$, then
\[
\|D^{2}u\|_{L^{\infty}(\Omega)}\leq C.
\]
Moreover, $D^{2}u$ has a modulus of continuity $\eta$ on $\overline{\Omega}$.

$(\romannumeral2)$ If $f\in C^{\alpha}(\overline{\Omega})$ with $0<\alpha<1$ and $\alpha\leq\mu$, then
\[
\|u\|_{C^{2,\alpha}(\overline{\Omega})}\leq C_{\alpha}.
\]

Here $C$, $\eta$ and $C_{\alpha}$ depend only on $n,k,\lambda,\Lambda,\mu,\beta,K$, the radius and $C^{2,\mu}$ bounds for the local graphs of $\partial\Omega$, and $\|\Phi\|_{C^{1,\mu}(\partial\Omega)}$, with additional dependence on $a_{0}$ when $a>0$.
In $(\romannumeral1)$, $C$ and $\eta$ also depend on the function $\Psi_{\omega}$, and in $(\romannumeral2)$, $C_{\alpha}$ also depends on $\alpha$ and $[f]_{C^{\alpha}(\overline{\Omega})}$.
\end{proposition}

\subsection{Mean oscillation of the Hessian}

Set $M=1+\sup_{\Omega}\Delta u$, $\delta=\min\{\mu,\beta\}$ and $F=\log\sigma_{k}$.
Use local coordinates in which $\Omega$ lies above the graph $S(y)=(y,\rho(y))$.
Extend $\nu\circ S$ and $\Phi\circ S$ with bounded $C^{1,\mu}$ norms and denote the extensions by $\nu$ and $\Phi$.
For an even, compactly supported smooth mollifier $\varrho$, set
\begin{align*}
T_{s}h(y)&=\int\varrho(z)h(y-sz)\,dz,\\
X(y,s)&=S(y)+sT_{s}\nu(y),\\
v&=e^{-as}(u\circ X)-sT_{s}\Phi(y).
\end{align*}
Since $0<\delta<1$, the extension $L_{h}(y,s)=sT_{s}h(y)$ of Gilbarg-Trudinger \cite[(6.68)--(6.70)]{GT} satisfies
\[
\|L_{h}\|_{C^{2,\delta}}\leq C\|h\|_{C^{1,\delta}},\quad L_{h}(y,0)=0,\quad (L_{h})_{s}(y,0)=h(y).
\]
For $R>0$, write $Q_{R}=\{(y,s):|y|\leq R,\ 0\leq s\leq R\}$.
Choose $R$ depending only on the boundary graph bounds so that $X$ is one-to-one on $Q_{4R}$, $DX$ and $(DX)^{-1}$ are uniformly bounded there, and $X(y,s)\in\Omega$ for $s>0$.
Since $X_{s}(y,0)=\nu(y)$, the boundary condition gives $v_{s}(y,0)=0$.
Set $H=e^{-as}D_{x}^{2}u\circ X$ and $P=(DX)^{-T}$.
The chain rule yields
\[
H=PD^{2}vP^{T}+B,\quad \|P\|_{C^{0,1}}+\|P^{-1}\|_{C^{0,1}}+\|B\|_{C^{\delta}}\leq C.
\]
Here $B$ involves only $u$, $Du$ and derivatives of $X$ and $L_{\Phi}$ of order at most two.
By \eqref{eqn2.1} and homogeneity, $|H|+|D^{2}v|\leq CM$ and $F(H)=\log f(X)-aks$.

For a unit vector $e$ in the $y$ variables, define
\[
J_{r}w(y,s)=\frac12\int_{-1}^{1}w(y+rte,s)\,dt,\quad
J_{r}^{+}w(y,s)=\int_{0}^{\infty}w(y,s+rt)e^{-t}\,dt.
\]

For the normal average, multiply $v$ by a smooth cutoff equal to one on $Q_{3R}$, independent of $s$ near $s=0$, and vanishing near $|y|=4R$ and $s=4R$.
Extend the product by zero to the half-space, still writing $v$ for the extension.
Then $v_{s}(y,0)=0$, $\|v\|_{C^{1,\beta}}\leq C$ and $\|D^{2}v\|_{\infty}\leq CM$.
Fix $z=(y,s)\in Q_{2R}$ and $0<r\leq\min\{1,R/4\}$.
For either average $J$, let $z_t$ be the point of integration and put $D(t)=D^{2}v(z_t)$.
Take $A(t)=H(z_t)$ for $z_t\in Q_{3R}$ and $A(t)=H(z)$ otherwise.
With $P$ and $B$ evaluated at the center, the change of coordinates gives
\[
\|A-PDP^{T}-B\|_{L^{2}(J)}\leq C(Mr+r^{\delta}).
\]
For $z_t\in Q_{3R}$, the Lipschitz bound for $P$ and the $C^{\delta}$ bound for $B$ give the pointwise error $C(Mr|t|+(r|t|)^{\delta})$.
Outside $Q_{3R}$ only the normal average contributes, with $t\geq R/r$ and $L^{2}$ error at most $CM e^{-R/(2r)}\leq CMr$.

Assume $JD\leq D^{2}v(z)+CMrI$.
The preceding bound gives $JA\leq H+C(Mr+r^{\delta})I$.
For $z_t\in Q_{3R}$, the Lipschitz bound for $X$ allows us to divide $[z,z_t]$ into at most $1+C|t|$ intervals whose endpoints have images at distance at most $r$.
Since $F(H)=\log f(X)-aks$ and $f\geq\lambda$, averaging gives $JF(A)\geq F(H)-C(\omega(r)+r)$ for any modulus $\omega\geq\omega_f$.

For $0\leq\theta\leq1$, $H_{\theta}=(1-\theta)H+\theta A(t)$ lies in $\Gamma_{k}$ and $\operatorname{tr}H_{\theta}\leq CM$.
Hence \eqref{eqn2.2} gives
\[
-D^{2}F(H_{\theta})[A-H,A-H]\geq\frac{|A-H|^{2}}{CM^{2}}.
\]
Taylor's formula, as in the interior trace estimate of Chen-Zhou-Zhu \cite[(2.12)--(2.15)]{CZZ}, gives
\[
|A-H|^{2}\leq CM^{2}\big(F(H)+DF(H)[A-H]-F(A)\big).
\]
Since $DF(H)>0$ and
\[
\operatorname{tr}DF(H)=(n-k+1)\frac{\sigma_{k-1}(H)}{\sigma_{k}(H)}\leq CM^{k-1},
\]
the bounds for $JA$ and $JF(A)$ give
\[
J|A-H|^{2}\leq CM^{2}\bigl(M^{k-1}(Mr+r^{\delta})+\omega(r)+r\bigr).
\]
With $D_{0}=D^{2}v(z)$, the coordinate error and the bound on $P^{-1}$ give
\[
\|D-JD\|_{L^{2}(J)}\leq\|D-D_{0}\|_{L^{2}(J)} \leq C\bigl(\|A-H\|_{L^{2}(J)}+Mr+r^{\delta}\bigr).
\]
Thus
\begin{align}\label{eqn3.1}
\|D-JD\|_{L^{2}(J)}&\leq E(r),\nonumber\\
E(r)&=C\big(M^{1+k/2}r^{1/2}+M^{(k+1)/2}r^{\delta/2}+M\sqrt{\omega(r)}\big).
\end{align}

\subsection{The Hessian bound}

\begin{proof}[Proof of the Hessian bound in Proposition \ref{thm3.1}]
Assume $\Psi_{\omega}(1)<\infty$.
Since $k(1-\beta)<1$ and $(k-1)(1-\beta)<\delta$, choose $\max\{k,(k-1)/\delta\}<L<1/(1-\beta)$.
Fix $0<r_{0}\leq\min\{1,R/4\}$ and put $r_{*}=r_{0}M^{-L}$.
As in the interior trace estimate of Lyu \cite[Lemma~5.1]{LyuKInterior}, set
\[
\mathcal{E}=r_{*}^{\beta-1}+\int_{0}^{r_{*}}E(r)\,\frac{dr}{r}.
\]
Then
\begin{align*}
\frac{\mathcal{E}}{M} &\leq C\big(M^{L(1-\beta)-1}+M^{(k-L)/2}+M^{(k-1-L\delta)/2} +\Psi_{\omega}(r_{*})\big)\\
&\longrightarrow 0\quad(M\rightarrow\infty).
\end{align*}

For any centered line average $J_{r}$ in direction $e$, put $V_{r}[w]=6(J_{r}w-w)/r^{2}$ and $K(t)=\tfrac{3}{2}(1-|t|)^{2}$.
Taylor's formula and integration by parts give, with the center $z$ fixed,
\begin{align}\label{eqn3.2}
V_{r}[w](z)&=\int_{-1}^{1}K(t)w_{ee}(z+rte)\,dt,\nonumber\\
r\partial_{r}V_{r}[w](z)&=-\int_{-1}^{1}(K(t)+tK'(t))w_{ee}(z+rte)\,dt.
\end{align}
Here $K$ has integral one, and $K+tK'$ is bounded with integral zero.

\emph{Estimates in boundary coordinates.}
In a tangential direction set $Z_{r}=V_{r}[v]$.
In the $s$ direction set $Z_{r}=W_{r}$, where $q=v_{ss}$ and
\[
W_{r}=\frac{J_{r}^{+}v-v}{r(s+r)}=\frac{J_{r}^{+}v_{s}}{s+r}.
\]
Integration by parts gives the second equality and
\begin{align}\label{eqn3.3}
(W_{r})_{s}&=\frac{sW_{r}-v_{s}}{r(s+r)},\nonumber\\
J_{r}^{+}q-W_{r}&=(s+r)(W_{r})_{s},\nonumber\\
r\partial_{r}W_{r}&=\frac{r}{s+r}\big(J_{r}^{+}(tq)-W_{r}\big).
\end{align}

For $z_{0}=(y_{0},s_{0})\in Q_{R}$ with $s_{0}>0$, maximize $Z_{r}-\psi$ on $Q_{2R}$, where $\psi(z)=C_{0}M|z-z_{0}|^{2}$.
Equation \eqref{eqn3.2} bounds $|V_{r}[v]|$ by $CM$, and $|v_{s}(y,s)|\leq CMs$ gives the same bound for $|W_{r}|$.
Choose $C_{0}$ so that $Z_{r}-\psi\leq0$ on $|y|=2R$ and on $s=2R$.
On $s=0$ we have $(Z_{r})_{s}=0$ by $v_{s}(y,0)=0$ and \eqref{eqn3.3}, while $\psi_{s}=-2C_{0}Ms_{0}<0$.
Hence every positive maximum is interior.

At such a maximum $DZ_{r}=D\psi$ and $D^{2}Z_{r}\leq D^{2}\psi$.
For $Z_{r}=V_{r}[v]$ and $Z_{r}=W_{r}$, respectively, this gives
\begin{align*}
J_{r}D^{2}v-D^{2}v&\leq CMr^{2}I,\\
J_{r}^{+}D^{2}v-D^{2}v&=r(s+r)D^{2}W_{r}+r(e_{s}\otimes DW_{r}+DW_{r}\otimes e_{s})\leq CMrI.
\end{align*}
Subtracting the mean of $v_{ee}$ in \eqref{eqn3.2} gives, by \eqref{eqn3.1}, $|r\partial_{r}V_{r}[v]|\leq CE(r)$.
For $W_{r}$, use
\[
J_{r}^{+}(tq)-W_{r} =J_{r}^{+}\big((t-1)(q-J_{r}^{+}q)\big)+(s+r)(W_{r})_{s}.
\]
Cauchy-Schwarz bounds the first term by $CE(r)$, and $r|(W_{r})_{s}|=r|\psi_{s}|\leq CMr$ at the maximum.
Hence \eqref{eqn3.3} gives $|r\partial_{r} W_{r}|\leq CE(r)$ as well.

At $r=r_{*}$, the $C^{1,\beta}$ bound gives $|V_{r}[v]|\leq Cr^{\beta-1}$.
Since $v_{s}(y,0)=0$, it also gives
\[
|J_{r}^{+}v_{s}|\leq C\int_{0}^{\infty}(s+rt)^{\beta}e^{-t}\,dt\leq C(s+r)^{\beta},
\]
so $|W_{r}|\leq Cr^{\beta-1}$.
The function $m(r)=(\max_{Q_{2R}}(Z_{r}-\psi))_{+}$ is locally Lipschitz for $r>0$.
Where $m$ is positive and differentiable, the two one-sided difference quotients at any maximizer $z$ give $m'(r)=\partial_{r}Z_{r}(z)$.
On $\{m=0\}$ the derivative vanishes almost everywhere.
Integrating from $r$ to $r_{*}$ bounds $Z_{r}(z_{0})$ by $C\mathcal{E}$.
As $r\downarrow0$, $V_{r}[v](z_{0})\rightarrow v_{ee}(z_{0})$ and $W_{r}(z_{0})\rightarrow v_{s}(z_{0})/s_{0}$.
Thus on $Q_{R}$, including $s=0$ by continuity,
\begin{equation}\label{eqn3.4}
D^{2}_{yy}v\leq C\mathcal{E} I,\quad v_{s}(y,s)\leq C\mathcal{E} s.
\end{equation}

Write $g^{ij}=(P^{T}P)_{ij}$.
At $s=0$, $X_{y_i}\cdot X_s=S_{y_i}\cdot\nu=0$ for $i<n$, so $g^{is}=0$ there.
The bounds for $P$ and $P^{-1}$ give $|g^{is}|\leq Cs$ for $i<n$ and $g^{ss}\geq c>0$.
From $0<\operatorname{tr}H=g^{ij}v_{ij}+\operatorname{tr}B$, \eqref{eqn3.4} and $|D^{2}v|\leq CM$, we obtain $v_{ss}\geq-C(\mathcal{E}+sM)$.
Integrating from $s=0$ and using $v_{s}(y,0)=0$, $Mr_{*}\leq1\leq\mathcal{E}$ and \eqref{eqn3.4}, we obtain for each fixed $A>0$
\[
|v_{s}(y,s)|\leq C_{A}\mathcal{E} s\quad ((y,s)\in Q_{R},\ 0\leq s\leq Ar_{*}).
\]

\emph{Centered differences in the original coordinates.}
Fix a unit vector $e$, let $d(x)=\operatorname{dist}(x,\partial\Omega)$ and take $0<r\leq r_{*}$.
For a constant $C_{1}$ independent of $e$, $r$ and $x$, we have
\begin{equation}\label{eqn3.5}
V_{r}[u](x)\leq C_{1}\mathcal{E}\quad\text{when }d(x)=r.
\end{equation}
For such $x$, the segment $x+rte$, $|t|\leq1$, lies in $\overline{\Omega}$ within $2r$ of a boundary point nearest to $x$.
In boundary coordinates centered at that point, the Lipschitz bound for $X^{-1}$ places the segment in $X(Q_{R})$ with $s\leq Ar$ for $r_{0}$ sufficiently small and a uniform constant $A$.
Define
\[
U_{0}(X(y,s))=e^{as}\big(v(y,0)+sT_{s}\Phi(y)\big).
\]
The bound on $v_{s}$ gives $|u-U_{0}|\leq C\mathcal{E} r^{2}$ on the segment.
In $(U_{0})_{ee}$, the term $e^{as}D^{2}_{yy}v(y,0)[\partial_{e}y,\partial_{e}y]$ is bounded above by \eqref{eqn3.4}.
The $C^{1}$ bound for $v$ and the $C^{2}$ bounds for $X^{-1}$ and $sT_{s}\Phi$ control the other terms, so $D_{x}^{2}U_{0}\leq C\mathcal{E}I$.
Taylor's formula for $U_{0}$ gives \eqref{eqn3.5}.

Set $b=C_{1}\mathcal{E}$.
For each $x\in\overline{\Omega}$ put $h_{x}(r)=(V_{r}[u](x)-b)_{+}$ when $r<d(x)$ and $h_{x}(r)=0$ otherwise.
By \eqref{eqn3.5}, $h_{x}$ is continuous at $r=d(x)$ whenever $0<d(x)\leq r_{*}$.
Formula \eqref{eqn3.2} and $|D^{2}u|\leq M$ give uniform Lipschitz bounds in $r$ for $h_{x}$ on compact subintervals of $(0,r_{*}]$.
Thus $m_{e}(r)=\max_{\overline{\Omega}} h_{x}(r)$ is locally Lipschitz.
At any differentiability point with $m_{e}(r)>0$, every maximizer $x$ has $d(x)>r$.
At such a maximizer, $D^{2}_{x}V_{r}[u](x)\leq0$ gives $J_{r}D^{2}u(x)\leq D^{2}u(x)$, and comparison at this fixed $x$ gives $m_{e}'(r)=\partial_{r} V_{r}[u](x)$.

Set $H_{t}=D^{2}u(x+rte)$.
Applying the Taylor estimate used to prove \eqref{eqn3.1} in the original coordinates, where $J_{r}H_{t}\leq H_{0}$, gives
\[
J_{r}|H_{t}-H_{0}|^{2}\leq 2M^{2}\bigl(\log f(x)-J_{r}(\log f)(x)\bigr)\leq CM^{2}\omega(r).
\]
Since $K+tK'$ has integral zero, \eqref{eqn3.2} and Cauchy-Schwarz give $|r m_{e}'(r)|\leq CM\sqrt{\omega(r)}$, also almost everywhere on $\{m_{e}=0\}$.
The $C^{1,\beta}$ bound gives $m_{e}(r_{*})\leq Cr_{*}^{\beta-1}$.
Integrating in $r$ and using the definition of $\mathcal{E}$ yield
\[
V_{r}[u](x)\leq b+Cr_{*}^{\beta-1} +CM\int_{0}^{r_{*}}\frac{\sqrt{\omega(t)}}{t}\,dt \leq C\mathcal{E}\quad (d(x)>r).
\]
Letting $r\downarrow0$ and summing over an orthonormal basis gives $M\leq1+C\mathcal{E}$.
Since $\mathcal{E}/M\to0$ uniformly for $\omega_f\leq\omega$ as $M\to\infty$, this bounds $M$, and \eqref{eqn2.1} gives the Hessian estimate.
\end{proof}

\subsection{Continuity of the Hessian}

\begin{proof}[Completion of the proof of Proposition \ref{thm3.1}]
Under the hypotheses of $(\romannumeral1)$, the Hessian bound places $D^{2}u$ in the compact convex set
\[
K_{0}=\{H\in\Gamma_{k}: |H|\leq C_{*},\ G(H)\geq\lambda^{1/k}\}.
\]
On $K_{0}$ the eigenvalues of $DG(H)$ are uniformly bounded above and away from zero.
Concavity and homogeneity of $G$ therefore give a uniformly elliptic concave operator on all symmetric matrices,
\[
\widehat{G}(A)=\inf_{H\in K_{0}}DG(H)[A],\quad \widehat{G}=G\quad\text{on }K_{0}.
\]
Freezing the right-hand side of $\widehat{G}(D^{2}u)=f^{1/k}$ at $x_{0}\in\overline{\Omega}$ gives an error at most $C\omega_{f}(r)$ on $B_{r}(x_{0})\cap\Omega$.
Write $\partial_{\nu}u-u=h$ with $h=\Phi+(a-1)u|_{\partial\Omega}$.
The $C^{1}$ and Hessian bounds give a uniform $C^{1,1}$ bound for $u|_{\partial\Omega}$ in boundary coordinates, so the first derivatives of $h$ and $\nu$ have modulus at most $Cr^{\mu}$.

Since $\omega_f\leq\min\{\omega,\Lambda-\lambda\}$,
\[
\int_{0}^{r}\frac{\omega_{f}(t)}{t}\,dt\leq (\Lambda-\lambda)^{1/2}\Psi_{\omega}(r).
\]
Dong-Li \cite[Assumption~2.6(4) and (6.14) in the proof of Theorem~2.7]{DongLiDini} therefore give a modulus of continuity $\eta$ for $D^{2}u$ with the dependence in $(\romannumeral1)$.

For $f\in C^{\alpha}(\overline{\Omega})$, take $\omega(r)=[f]_{C^{\alpha}(\overline{\Omega})}r^{\alpha}$ in $(\romannumeral1)$.
Fix $x_{0}\in\overline{\Omega}$, let $H_{0}=D^{2}u(x_{0})$ and set
\[
E_{0}=G(D^{2}u)-G(H_{0})-DG(H_{0})[D^{2}u-H_{0}],\quad N=[D^{2}u]_{\alpha;\Omega}.
\]
For $x,y\in B_{r}(x_{0})\cap\overline{\Omega}$, the segment joining $D^{2}u(x)$ and $D^{2}u(y)$ lies in $K_{0}$ and stays within $\eta(r)$ of $H_{0}$.
Integrating $DG-DG(H_{0})$ along the segment gives $[E_{0}]_{\alpha;B_{r}(x_{0})\cap\Omega}\leq C\eta(r)N$.

Take a smooth cutoff $\zeta$ supported in $B_{r}(x_{0})$ and equal to one on $B_{r/2}(x_{0})$.
Since $\|E_{0}\|_{\infty}\leq C$, the product estimate gives $\|\zeta E_{0}\|_{C^{\alpha}(\overline{\Omega})}\leq C_{r}+C\eta(r)N$.
On a fixed interior ball or, after flattening the boundary, on a fixed boundary neighborhood, apply the Schauder estimates of Gilbarg-Trudinger \cite[Theorem~6.2 and Lemma~6.29]{GT} to $\zeta u$ for the operator $DG(H_{0})[D^{2}\cdot]$.
Homogeneity gives $DG(H_{0})[D^{2}u]=f^{1/k}-E_{0}$.
The interior cutoff terms have $C^{\alpha}$ norms bounded by $C_{r}$, and $\partial_{\nu}(\zeta u)=\zeta(\Phi+au)+u\partial_{\nu}\zeta$ has $C^{1,\alpha}$ norm bounded by $C_{r}$ since $\alpha\leq\mu$.
The fixed radii give
\[
[D^{2}u]_{\alpha;B_{r/2}(x_{0})\cap\Omega}\leq C_{r}+C\eta(r)N
\]
with $C$ independent of $r$ and $x_{0}$.
Choose $r$ so that $C\eta(r)<1/2$.
Taking $x_{0}=x$ for $|x-y|<r/2$ and using the Hessian bound for $|x-y|\geq r/2$ gives $N\leq C_{r}+N/2$.
\end{proof}

\section{Existence and uniqueness}

\subsection{A comparison estimate}

Let $g=f^{1/k}$ and let $\widetilde{G}$ denote the extension of $G$ by zero outside $\Gamma_{k}$.
For continuous $k$-convex $u$ and positive continuous $f$, Trudinger-Wang \cite[p.~586]{TWHessian} identify $\mu_{k}[u]=f\,dx$ with the viscosity equation $\widetilde{G}(D^{2}u)=g$ in $\Omega$.

\begin{lemma}\label{thm4.1}
Let $2\leq k\leq n$, let $\Omega$ be a bounded $C^{2}$ domain, and let $u\in C^{1}(\overline{\Omega})$ be a $k$-convex solution of \eqref{eqn1.1} with positive $f\in C(\overline{\Omega})$.
For $w\in C^{2}(\overline{\Omega})$ with $D^{2}w\in\Gamma_{k}$ on $\overline{\Omega}$, set $d=\|G(D^{2}w)-g\|_{L^{\infty}(\Omega)}$ and $D=\operatorname{diam}\Omega$.

$(\romannumeral1)$ If $u_{\nu}=\varphi+c$ pointwise on $\partial\Omega$ with $\varphi\in C(\partial\Omega)$ and $c\in\mathbb{R}$, then
\[
\min_{\partial\Omega}(w_{\nu}-\varphi)-Dd\leq c\leq\max_{\partial\Omega}(w_{\nu}-\varphi)+Dd.
\]

$(\romannumeral2)$ If $u_{\nu}=au+\Phi$ pointwise on $\partial\Omega$ with $a>0$ and $\Phi\in C(\partial\Omega)$, then
\begin{equation}\label{eqn4.1}
\min_{\partial\Omega}h-Cd\leq a(u-w)\leq\max_{\partial\Omega}h+Cd\quad\text{on }\overline{\Omega},
\end{equation}
where $h=B_{a}w-\Phi$ and $C=D+aD^{2}/2$.
\end{lemma}

\begin{proof}
In $(\romannumeral1)$ take $a=0$ and $\Phi=\varphi+c$, so $h=w_{\nu}-\varphi-c$.
Fix $x_{*}\in\Omega$, put $Q(x)=|x-x_{*}|^{2}/2$ and take $s>d/G(I)$.
Superadditivity of $G$ on $\Gamma_{k}$ and positivity of $g$ give
\[
\widetilde{G}(D^{2}w-sI)<g<G(D^{2}w+sI).
\]
The interior viscosity inequalities force the maximum $M$ of $u-w+sQ$ and the minimum $m$ of $u-w-sQ$ to occur on $\partial\Omega$.
At the maximum, $(u-w+sQ)_{\nu}\leq0$, and at the minimum, $(u-w-sQ)_{\nu}\geq0$.
The boundary condition $u_{\nu}=au+\Phi$ therefore gives
\[
aM\leq\max_{\partial\Omega}(h-sB_{a}Q),\quad am\geq\min_{\partial\Omega}(h+sB_{a}Q).
\]
Since $m\leq u-w\leq M$, $G(I)\geq1$ and $\|B_{a}Q\|_{\infty}\leq D+aD^{2}/2$, letting $s\downarrow d/G(I)$ proves both estimates.
\end{proof}

\subsection{Continuous densities}

\begin{proof}[Proof of Theorem \ref{thm1.1}]
Let $d_{\Omega}$ be the signed distance to $\partial\Omega$, positive in $\Omega$.
Convexity gives $d_{\Omega}(x)=\inf_{y\in\partial\Omega}(x-y)\cdot\nu(y)$, so $d_{\Omega}$ is concave and $1$-Lipschitz.
Mollify $d_{\Omega}$ at scale $\eta_{j}\downarrow0$ to obtain $d_{j}$, and set $\Omega_{j}=\{d_{j}>-2\eta_{j}\}$.
Since $|d_{j}-d_{\Omega}|\leq\eta_{j}$, we have $\overline{\Omega}\subset\Omega_{j}\subset\{d_{\Omega}>-3\eta_{j}\}$.
Near $\partial\Omega$, the signed distance is $C^{2,1}$ with $|Dd_{\Omega}|=1$, and $d_{j}\to d_{\Omega}$ in $C^{2}$ with uniform $C^{2,1}$ bounds.
The implicit function theorem therefore gives smooth local graphs for $\partial\Omega_{j}$ over balls of a common radius, with uniform $C^{2,1}$ bounds and $C^{2}$ convergence to the graphs of $\partial\Omega$.
In particular, the principal curvatures of $\partial\Omega_{j}$ have a common positive lower bound for all large $j$.

Write $\Psi=\varphi$ for the Neumann problem and $\Psi=\Phi$ for the Robin problem.
Extend $\Psi$ constantly along the normals near $\partial\Omega$, multiply by a cutoff equal to one near the boundary, and mollify.
The resulting functions $\Psi_{j}$ have uniformly bounded $C^{1,1}$ norms and converge to $\Psi$ uniformly on $\partial\Omega$.
Let $g_{j}$ be the mollification at scale $\eta_{j}$ of $g\circ P$, where $P$ is the nearest-point projection onto $\overline{\Omega}$.
Since $P$ is $1$-Lipschitz, $\lambda^{1/k}\leq g_{j}\leq\Lambda^{1/k}$, $g_{j}\to g$ uniformly on $\overline{\Omega}$, and $\omega_{g_{j}^{k}}\leq C\omega_{f}$.

For the Neumann problem, take $a=0$, $b_{j}=1/j$ and $a_{0}=1$, following Lions-Trudinger-Urbas \cite[Theorem~4.4]{LTU} and Qiu-Xia \cite[Proposition~5 and proof of Theorem~1]{QX}.
For a fixed Robin coefficient $a>0$, take $b_{j}=a$ and choose $a_{0}\geq a$.
Solve
\[
G(D^{2}w_{j})=g_{j}\quad\text{in }\Omega_{j},\quad (w_{j})_{\nu_{j}}-b_{j}w_{j}=\Psi_{j}\quad\text{on }\partial\Omega_{j},
\]
where $\nu_{j}$ is the inward unit normal to $\partial\Omega_{j}$.
After the change of variables $y=b_{j}x$, the function $W(y)=b_{j}^{2}w_{j}(y/b_{j})$ satisfies
\[
G(D^{2}W)=g_{j}(y/b_{j})\quad\text{in }b_{j}\Omega_{j},\quad W_{\nu}-W=b_{j}\Psi_{j}(y/b_{j})\quad\text{on }\partial(b_{j}\Omega_{j}).
\]
Ma-Qiu \cite[Theorem~1]{MQ} therefore give a classical $k$-admissible solution.
For each $j$, $D^{2}w_{j}$ ranges over a compact subset of $\Gamma_{k}$ since $g_{j}>0$ on $\overline{\Omega_{j}}$.
Schauder estimates then give smoothness up to the boundary as in Lemma \ref{thm2.3}.

Let $m_{j}$ be the mean of $w_{j}$ over $\Omega_{j}$ and set $v_{j}=w_{j}-m_{j}$ and $c_{j}=b_{j}m_{j}$, so that
\[
(v_{j})_{\nu_{j}}-b_{j}v_{j}=\Psi_{j}+c_{j}\quad\text{on }\partial\Omega_{j}.
\]
By Lemma \ref{thm2.1} and Proposition \ref{thm2.4},
\[
|c_{j}|+\|v_{j}\|_{W^{2,p}(\Omega_{j})}\leq C_{p}\quad (1<p<\infty,\ 0<b_{j}\leq a_{0}).
\]
For $p>n$, Morrey's inequality gives a uniform $C^{1,1-n/p}$ bound up to $\partial\Omega_{j}$ by the uniform boundary graph bounds.

Pass to a subsequence with $v_{j}\to v$ in $C^{1}(\overline{\Omega})$ and $c_{j}\to c$.
Weak compactness, applied diagonally to integer exponents $p\geq2$, gives $v\in W^{2,p}(\Omega)$ for every $1<p<\infty$.
Since $\int_{\Omega_{j}}v_{j}=0$, $|\Omega_{j}\setminus\Omega|\rightarrow0$, and $\|v_{j}\|_{\infty}$ is bounded, $\int_{\Omega}v=0$.
The limit is $k$-convex, and the weak continuity theorem of Trudinger-Wang \cite[Theorem~1.1]{TWHessianI} gives $\mu_{k}[v]=f\,dx$.

For $x\in\partial\Omega$, let $y_{j}\in\partial\Omega_{j}$ have the same tangential coordinates in a local graph.
Then $y_{j}\to x$ and $\nu_{j}(y_{j})\to\nu(x)$ uniformly on $\partial\Omega$.
Since $Dv_{j}$, $v_{j}$ and $\Psi_{j}$ are equicontinuous and $b_{j}\to a$, the boundary equation at $y_{j}$ gives
\[
e_{j}:=\|B_{a}v_{j}-(\Psi+c_{j})\|_{C(\partial\Omega)}\longrightarrow0.
\]
Thus $B_{a}v=\Psi+c$ pointwise on $\partial\Omega$.
Weak lower semicontinuity gives $|c|+\|v\|_{W^{2,p}(\Omega)}\leq C_{p}$ for every $1<p<\infty$.
For $a=0$, this gives \eqref{eqn1.5} for the normalized Neumann pair $(c,v)$.
For $a>0$, $u_{a,\Psi}:=v+c/a$ satisfies $B_{a}u_{a,\Psi}=\Psi$ and \eqref{eqn1.6}, with $a\bar u_{a,\Psi}=c$.

Let $u\in C^{1}(\overline{\Omega})$ be any $k$-convex solution of \eqref{eqn1.1}.
If $u_{\nu}=\varphi+c'$ on $\partial\Omega$, applying part $(\romannumeral1)$ of Lemma \ref{thm4.1} to $w=v_{j}$ from the Neumann approximation gives
\[
|c'-c_{j}|\leq e_{j}+(\operatorname{diam}\Omega)\|g_{j}-g\|_{L^{\infty}(\Omega)}\to0,
\]
so $c'=c$.
If $B_{a}u=\Phi$ on $\partial\Omega$ for $a>0$ and $\Phi\in C(\partial\Omega)$, take $w=v_{j}+c_{j}/a$ in \eqref{eqn4.1} for the Robin approximations with prescribed value $\Psi$.
Since $B_{a}w\to\Psi$ uniformly on $\partial\Omega$ and $G(D^{2}w)=g_{j}\to g$ uniformly on $\overline{\Omega}$, we obtain
\begin{equation}\label{eqn4.2}
a\|u-u_{a,\Psi}\|_{C(\overline{\Omega})}\leq\|\Phi-\Psi\|_{C(\partial\Omega)}.
\end{equation}
Taking $\Phi=\Psi$ proves uniqueness for the Robin problem.

For the Neumann problem, suppose $u_{\nu}=\varphi+c$ on $\partial\Omega$ and $\int_{\Omega}u=0$, and fix $p>n$.
Choose $U_{j}\in C^{\infty}(\mathbb{R}^{n})$ converging uniformly to $u$ on $\partial\Omega$ and $a_{j}\downarrow0$ with $a_{j}\|U_{j}\|_{C^{1,1}(\partial\Omega)}\leq1$.
Let $z_{j}$ be the Robin solution with coefficient $a_{j}$ and boundary value $\varphi+c-a_{j}U_{j}$.
Since $B_{a_{j}}u=\varphi+c-a_{j}u$ pointwise, \eqref{eqn4.2} gives
\[
\|u-z_{j}\|_{C(\overline{\Omega})}\leq\|u-U_{j}\|_{C(\partial\Omega)}\longrightarrow0.
\]
The uniform $C^{1,1}$ bound for the boundary values gives a uniform $W^{2,p}$ bound for $z_{j}-\bar z_{j}$.
Since $\bar z_{j}\to\bar u=0$, weak compactness gives $u\in W^{2,p}(\Omega)$.

For any continuous $k$-convex $u\in W_{\mathrm{loc}}^{2,k}(\Omega)$,
\begin{equation}\label{eqn4.3}
\mu_{k}[u]=\sigma_{k}(D^{2}u)\,dx.
\end{equation}
Indeed, the local mollifications $u_{\epsilon}$ are $k$-convex by Trudinger-Wang \cite[Lemma~2.3]{TWHessian}, and $D^{2}u_{\epsilon}\rightarrow D^{2}u$ in $L^{k}_{\mathrm{loc}}$.
Since $\sigma_{k}$ is a polynomial of degree $k$, the densities converge in $L^{1}_{\mathrm{loc}}$ and weak continuity gives \eqref{eqn4.3}.
Since $p>n\geq k$, \eqref{eqn4.3} gives $\sigma_{k}(D^{2}u)=f$ almost everywhere for each solution above.
The mollified Hessians lie in $\overline{\Gamma}_{k}$, so $D^{2}u\in\overline{\Gamma}_{k}$ almost everywhere and $f>0$ gives $D^{2}u\in\Gamma_{k}$ there.

Let $v$ be the normalized Neumann solution obtained by approximation and put $w=u-v$, so that $w_{\nu}=0$ on $\partial\Omega$.
Write
\[
M=\max_{\overline{\Omega}}w,\quad D=\operatorname{diam}\Omega,\quad S_{\varepsilon}=\{x\in\Omega:M-\varepsilon D^{2}/2\leq w(x)<M\}.
\]
Following Savin \cite[Lemma~2.1 and (4)]{SavinContact}, fix $y\in\Omega$ with $w(y)<M$ and $0<\varepsilon\leq1$, and maximize $w(x)-\varepsilon|x-y|^{2}/2$ over $x\in\overline{\Omega}$.
Define $T_{\varepsilon}(x)=x-\varepsilon^{-1}Dw(x)$.
On $\partial\Omega$ the inward derivative is $-\varepsilon(x-y)\cdot\nu(x)>0$ by convexity, so every maximizer lies in $\Omega$ and satisfies $T_{\varepsilon}(x)=y$.
Comparison with a maximum point of $w$ gives $w(x)\geq M-\varepsilon D^{2}/2$.
If $w(x)=M$, then $Dw(x)=0$ and hence $x=y$, contradicting $w(y)<M$.
Thus $x\in S_{\varepsilon}$, and wherever $Dw$ is differentiable at such a point, $X:=DT_{\varepsilon}(x)=I-\varepsilon^{-1}D^{2}w(x)\geq0$.

At almost every $x\in\Omega$ where $X=DT_{\varepsilon}(x)\geq0$, we have $D^{2}u+\varepsilon X=D^{2}v+\varepsilon I$ and $G(D^{2}u)=G(D^{2}v)$.
By the Maclaurin inequality, superadditivity and the tangent plane inequality for $G$ at $D^{2}v$,
\[
\binom{n}{k}^{1/k}(\det X)^{1/n}\leq G(X)\leq DG(D^{2}v)[I]
=\frac{n-k+1}{k}f^{1/k-1}\sigma_{k-1}(D^{2}v)\leq C|D^{2}v|^{k-1}.
\]
The second inequality uses $\varepsilon G(X)\leq G(D^{2}v+\varepsilon I)-G(D^{2}v)$, and the last uses $f\geq\lambda$.
Since $T_{\varepsilon}\in W^{1,p}(\Omega;\mathbb{R}^{n})$ with $p>n$, it is differentiable almost everywhere by Evans \cite[Section~5.8.3, Theorem~5]{Evans}.
By Marcus-Mizel \cite[Corollaries~1 and~3]{MarcusMizel}, $T_{\varepsilon}$ maps null sets to null sets and satisfies the area inequality.
Thus $T_{\varepsilon}(S_{\varepsilon}\cap\{DT_{\varepsilon}\geq0\})$ covers $\{x\in\Omega:w(x)<M\}$ up to a null set, and
\[
|\{x\in\Omega:w(x)<M\}|\leq C\int_{S_{\varepsilon}}|D^{2}v|^{n(k-1)}\,dx.
\]
The integrand is in $L^{1}(\Omega)$ by the Sobolev bounds for $v$, and $S_{\varepsilon}$ decreases to the empty set as $\varepsilon\downarrow0$.
It follows that $w=M$ throughout $\Omega$, and the zero means give $u=v$.

Uniqueness and the zero mean of $v$ determine every subsequential limit $(c,v)$, so $(c_{j},v_{j}|_{\overline{\Omega}})\to(c,v)$ in $\mathbb{R}\times C^{1}(\overline{\Omega})$ for both problems.

On the fixed domain $\Omega$, take $u_{a}=u_{a,\varphi}$ and let $(c,u)$ be the normalized Neumann solution pair for $\varphi$.
The uniform estimate for $|a\bar u_{a}|+\|u_{a}-\bar u_{a}\|_{W^{2,p}(\Omega)}$ with $p>n$ gives relative compactness of $(a\bar u_{a},u_{a}-\bar u_{a})$ in $\mathbb{R}\times C^{1}(\overline{\Omega})$ as $a\downarrow0$.
By weak continuity of the Hessian measure and the boundary identity
\[
(u_{a}-\bar u_{a})_{\nu}=\varphi+a\bar u_{a}+a(u_{a}-\bar u_{a}),
\]
every limit pair solves the normalized Neumann problem.
Hence $(a\bar u_{a},u_{a}-\bar u_{a})\to(c,u)$ in $\mathbb{R}\times C^{1}(\overline{\Omega})$ as $a\downarrow0$.
\end{proof}

\subsection{Classical solutions}

\begin{proof}[Proof of Theorem \ref{thm1.2}]
Let $v_{j}=w_{j}-m_{j}$ be the approximations in Section~4.2, and set $p=2nk$ and $\beta=1-n/p$.
Since $\sqrt{\omega_{f}(r)}\log 2\leq\Psi_{\omega_{f}}(2r)$ for $0<r\leq1/2$, the density bounds and $\Psi_{\omega_{f}}$ control the modulus in Proposition \ref{thm2.4}.
Thus the uniform $W^{2,p}$ estimate gives the $C^{1,\beta}$ bound in Proposition \ref{thm3.1} with $\mu=1$.
By the uniform boundary graph and boundary value bounds in Section~4.2 and $\omega_{g_{j}^{k}}\leq C\omega_{f}$, part $(\romannumeral1)$ of Proposition \ref{thm3.1} gives a uniform bound and a common modulus of continuity for $D^{2}v_{j}$ on $\overline{\Omega_{j}}$.

Compactness of the Hessians and the $C^{1}$ convergence in Section~4.2 give $v_{j}\to v$ in $C^{2}(\overline{\Omega})$.
The Hessians lie in a common compact subset of $\Gamma_{k}$, so $v$ is $k$-admissible and satisfies \eqref{eqn1.1} pointwise.
The bound $|c|+\|v\|_{C^{2}(\overline{\Omega})}\leq C$ gives \eqref{eqn1.8} for $a=0$ and \eqref{eqn1.9} for $u_{a,\Psi}=v+c/a$ when $a>0$.
In both cases the Hessian is $D^{2}v$ and inherits the common modulus of continuity.
\end{proof}

\begin{proof}[Proof of Corollary \ref{thm1.3}]
For $f\in C^{\alpha}(\overline{\Omega})$ the approximating densities satisfy $[g_{j}^{k}]_{\alpha;\Omega_{j}}\leq C[f]_{\alpha;\Omega}$ with $C=C(k,\lambda,\Lambda)$.
By part $(\romannumeral2)$ of Proposition \ref{thm3.1}, $\|v_{j}\|_{C^{2,\alpha}(\overline{\Omega_{j}})}\leq C_{\alpha}$.
This bound and the $C^{1}$ convergence in Section~4.2 give $v_{j}\to v$ in $C^{2}(\overline{\Omega})$ by compactness.
Passing to the limit in the H\"older quotients gives $|c|+\|v\|_{C^{2,\alpha}(\overline{\Omega})}\leq C_{\alpha}$, hence \eqref{eqn1.10} for $a=0$ and \eqref{eqn1.11} for $u_{a,\Psi}=v+c/a$ when $a>0$.
\end{proof}

\Needspace{9\baselineskip}
\section{Counterexamples}

\begin{example}\label{thm5.1}
Let $3\leq k\leq n-2$.
For each $a\geq0$ there exist a smooth bounded nonconvex domain $\Omega$ with $0\in\Omega$ and strictly $(k-1)$-convex boundary and a convex solution $U\in C^{1,1/3}(\overline{\Omega})$ of \eqref{eqn1.1} with $f\equiv1$.
For every ball $B\subset\Omega$ centered at the origin, $U\notin C^{1,\gamma}(B)$ whenever $1/3<\gamma\leq1$.

$(\romannumeral1)$ If $a=0$, then $\varphi:=U_{\nu}$ belongs to $C^{\infty}(\partial\Omega)$ and $(0,U-\bar U)$ solves the normalized Neumann problem \eqref{eqn1.1}--\eqref{eqn1.2}.
For this $\varphi$, no choice of $c$ gives a $k$-convex solution in $C^{1,\gamma}(\overline{\Omega})$ for any $1/3<\gamma\leq1$.

$(\romannumeral2)$ If $a>0$, then $\Phi:=U_{\nu}-aU$ belongs to $C^{\infty}(\partial\Omega)$ and $U$ is the unique $k$-convex solution in $C^{1}(\overline{\Omega})$ of the Robin problem \eqref{eqn1.1}, \eqref{eqn1.3}.
In particular, this problem has no $k$-convex solution in $C^{1,\gamma}(\overline{\Omega})$ for any $1/3<\gamma\leq1$.
\end{example}

\begin{proof}
Fix $a\geq0$, write $x=(y,t,z)\in\mathbb{R}^{2}\times\mathbb{R}\times\mathbb{R}^{n-3}$ and set $s=4/3$.
Following Pogorelov \cite{Pogorelov1971}, set
\[
S(y,t)=|y|^{s}h(t),\quad P(z)=\tfrac12\sum_{i=1}^{k-3}z_i^2,\quad U=S+P,
\]
where $h$ is the smooth positive local solution on $|t|<d$ of
\[
s^{2}h\big((s-1)hh''-s(h')^{2}\big)=1,\quad h(0)=1,\quad h'(0)=0.
\]
For $r=|y|>0$, the $y$-direction perpendicular to $y$ is an eigendirection of $D^{2}_{y,t}S$ with eigenvalue $sh r^{s-2}$.
In the radial direction $S_{rr}=s(s-1)hr^{s-2}>0$, and
\[
\det D^{2}_{y,t}S=s^{2}h\big((s-1)hh''-s(h')^{2}\big)r^{3s-4}=1.
\]
Thus $D^{2}_{y,t}S>0$ for $y\ne0$, and $S$ is convex throughout $|t|<d$ since $DS$ extends continuously by zero to $y=0$.
For $y\ne0$, the eigenvalues of $D^{2}U$ are those of $D^{2}_{y,t}S$ together with $k-3$ ones and $n-k$ zeros, so $\sigma_k(D^2U)=1$ (see Urbas \cite[(6.23)--(6.24)]{UrbasOblique}).

Set $V=U+|x|^{2}/2$.
Applying $\sigma_{k}(A)\leq\det(I+A)$ for $A\geq0$ to the Hessians of local mollifications of $U$ gives $\mu_{k}[U]\leq\mu_{n}[V]$ by weak continuity (Trudinger-Wang \cite[Theorem~1.1]{TWHessianI}).
Since $V$ is convex and differentiable and $DV(\{y=0\})\subset\{y=0\}$, the subgradient formula of Trudinger-Wang \cite[(1.5)]{TWHessianI} gives $\mu_{n}[V](\{y=0\})=0$.
Hence $\mu_k[U]=dx$ throughout $|t|<d$.

Adapting the construction of Weng \cite[proof of Proposition~3.3, Step~3]{Weng}, write $X=(Y,T,Z)=x/R$ for $R>0$ and set
\[
q=|Y|^{2},\quad H_{0}=|Z|^{2}+T^{2}+\eta(q)-1,
\]
where $\eta$ is smooth, convex, zero on $[0,1]$, strictly increasing thereafter and unbounded.
The set $\{H_{0}<0\}$ is bounded, and its boundary is smooth since
\[
X\cdot DH_0=2\big(|Z|^{2}+T^{2}+q\eta'(q)\big)>0\quad\text{on }\{H_{0}=0\}.
\]
The principal curvatures are the eigenvalues of $D^{2}H_{0}/|DH_{0}|$ restricted to the tangent plane and are nonnegative since $D^{2}H_{0}\geq0$.
For tangent vectors $\xi$ with $\xi_{Y}=0$, $D^{2}H_{0}[\xi,\xi]=2|\xi|^{2}$.
This subspace has dimension at least $n-3\geq k-1$, so at least $k-1$ principal curvatures are positive.
By compactness, each $\sigma_j(\kappa)$, $1\leq j\leq k-1$, has a positive lower bound.

Near $q=0$ replace the defining function by $|Z|^{2}+J(q,T)$, with $J(0,T)=T^{2}-1$.
The inward normal is proportional to $-(2YJ_{q},J_{T},2Z)$.
Using $|Z|^{2}=-J$ on the boundary, the condition $S_{\nu}=aS$ for $q>0$ becomes
\begin{equation}\label{eqn5.1}
2sJ_{q}+R\frac{h'(RT)}{h(RT)}J_{T}+aR\sqrt{4qJ_{q}^{2}+J_{T}^{2}-4J}=0.
\end{equation}
At $q=0$ the radicand is $4$ and the derivative of the left-hand side with respect to $J_q$ is $2s$, so \eqref{eqn5.1} determines $J_q$ locally.
The characteristics depend smoothly on $R$, and the map from the initial parameter to $T$ is the identity at $q=0$.
The inverse function theorem therefore gives a local solution $J_R$ smooth in $(q,T,R)$ (Evans \cite[Section~3.2.4]{Evans}).
For the prescribed $a$, compactness of $[-3/2,3/2]$ gives $q_0\in(0,1)$ and $R_0>0$ such that $J_R$ exists on $0\leq q<q_0$, $|T|\leq3/2$ whenever $0\leq R<R_0$.
At $R=0$, \eqref{eqn5.1} gives $J_0=T^2-1$.

Choose a smooth cutoff $\chi(q)$ supported in $q<q_0$ and equal to one near zero.
Set $H_R=H_0+\chi(q)(J_R-J_0)$ and take $\Omega=R\{H_R<0,\ |T|<3/2\}$.
For small $R$, the set $\{H_R<0,\ |T|<3/2\}$ contains the origin and stays a positive distance from $|T|=3/2$.
Since $H_R\to H_0$ in $C^2$ near $\{H_0=0\}$ and the perturbation is uniformly small, $X\cdot DH_R>0$ on $\{H_R=0,\ |T|<3/2\}$.
Thus each ray from the origin meets the boundary exactly once, and $\Omega$ is a smooth bounded domain.
The $C^{2}$ convergence preserves strict $(k-1)$-convexity for small $R$, and we choose $R$ so that $\overline{\Omega}\subset\{|t|<d\}$.
At $(Y,T,Z)=(0,1,0)$, \eqref{eqn5.1} gives the principal curvature of $\partial\Omega$ in each $Y$-direction as
\[
\frac{(J_R)_{q}(0,1)}{R}=-\frac{1}{s}\left(\frac{h'(R)}{h(R)}+a\right).
\]
Since $h'(0)=0$ and $h''>0$ near zero, this curvature is negative and $\Omega$ is nonconvex.
By \eqref{eqn5.1} and continuity, $U_{\nu}-aU=P_{\nu}-aP$ on $\partial\Omega$ near $y=0$.
Away from $y=0$, $U$ is smooth, so $U_{\nu}-aU\in C^{\infty}(\partial\Omega)$.
For $a=0$, subtracting $\bar U$ gives a normalized Neumann solution with $\varphi=U_\nu$ and $c=0$.
The factor $|y|^{4/3}$ gives $U\in C^{1,1/3}(\overline{\Omega})$, and $|DU(re_1)-DU(0)|=sr^{1/3}$ along the first $y$-axis.

Let $v\in C^{1}(\overline{\Omega})$ be $k$-convex with $\mu_{k}[v]=dx$.
By the comparison principle of Trudinger-Wang \cite[Theorem 3.1]{TWHessianI}, $v-U$ attains its minimum $m$ and maximum $M$ on $\partial\Omega$.

In $(\romannumeral1)$, if $v_{\nu}=\varphi+c$ pointwise on $\partial\Omega$, then $(v-U)_{\nu}=c$ is nonpositive at a boundary maximum and nonnegative at a boundary minimum, so $c=0$.
Suppose further that $v\in C^{1,\gamma}(\overline{\Omega})$ for some $1/3<\gamma\leq1$, and set $w=v-U-m$ and $E=\{x\in\overline{\Omega}:w(x)=0\}$.
Fix $x_0=(0,t_0,z_0)\in\overline{\Omega}$ and a unit vector $e$ in the $y$-plane.
Use the line $x(\tau)=x_0+\tau e$ if $x_0\in\Omega$.
If $x_0\in\partial\Omega$, the $y$-derivatives of the defining function vanish at $x_0$, so $e$ is tangent and we may take a boundary curve $x(\tau)=x_0+\tau e+O(\tau^2)$.
The symmetric second difference of $U$ along this line or curve is $2h(t_0)|\tau|^{4/3}+o(|\tau|^{4/3})$, whereas that of $v$ is $O(|\tau|^{1+\gamma})$.
Thus the second difference of $v-U$ is negative for small $\tau\ne0$, so $x_0\notin E$.

If $E$ meets $\Omega$, then $\partial E\cap\Omega\ne\varnothing$ since $0\notin E$ and $\Omega$ is connected.
Choose $x_*\in\Omega\setminus E$ sufficiently close to a point of $\partial E\cap\Omega$ that $\overline B_{\rho}(x_*)\subset\Omega\cap\{y\ne0\}$, where $\rho=\operatorname{dist}(x_*,E)$.
If $E\subset\partial\Omega$, take a small interior ball $B_{\rho}(x_*)$ tangent to $\partial\Omega$ at a point of $E$, with $y\ne0$ on its closure.
On $\rho/2\leq|x-x_*|\leq\rho$, the linearization of $\sigma_k$ at $D^2U$ is uniformly elliptic.
Thus for large $b$ and small $\delta>0$, adding $\delta\phi$ to $U$, where $\phi=e^{-b|x-x_*|^2}-e^{-b\rho^2}$, gives an admissible function with $\sigma_k(D^2(U+\delta\phi))>1$.
Since $w>0$ on the inner sphere and $w\geq0$ on the outer sphere, comparison gives $w\geq\delta\phi$ throughout the annulus.
At a contact point in $E\cap\partial B_{\rho}(x_*)$, this bound gives a positive derivative of $w$ toward $x_*$.
At an interior minimum $Dw=0$, and at a boundary contact the direction toward $x_*$ is the inward normal and $w_\nu=0$, giving a contradiction in both cases.

For $(\romannumeral2)$, suppose that $v_{\nu}=av+\Phi$ pointwise on $\partial\Omega$.
At a boundary maximum and minimum, $(v-U)_{\nu}=a(v-U)$ gives $aM\leq0\leq am$, whence $v=U$ since $a>0$.
\end{proof}

\Needspace{7\baselineskip}
\begin{example}\label{thm5.2}
Let $2\leq k\leq n$.
For some positive $f\in C(\overline{B_{1}})$ whose modulus of continuity fails the Dini condition, \eqref{eqn1.1} has a convex solution $u$ with $D^{2}u\notin L^{\infty}(B_{1})$ and $u\in W^{2,p}(B_{1})$ for every $1<p<\infty$.

$(\romannumeral1)$ For $\varphi\equiv-1$, the unique normalized Neumann solution pair is $(0,u-\bar u)$.

$(\romannumeral2)$ For every $a>0$, the unique Robin solution with $\Phi\equiv-1-a/2$ is $u$.

For these boundary values, neither problem admits a $k$-convex solution in $C^{1,1}(\overline{B_{1}})$.
\end{example}

\begin{proof}
We adapt the logarithmic example of Wang \cite{WangCounter}, extended to the quadratic Hessian equation in higher dimensions by Chen-Jian-Tu-Zhou \cite{CJTZ}.
For small $\varepsilon>0$ and $0<|x|\leq1$, set $t=\log(1/|x|)$ and
\[
L=1+\varepsilon\log(1+t^2),\quad b=L^{-1/(k-1)},\quad
A=\operatorname{diag}(2L-1,b,\ldots,b),\quad u(x)=\tfrac12 x^T A x,
\]
with $u(0)=0$.
The first two $t$-derivatives of $L$ and $b$ are bounded by $C\varepsilon/(1+t)$ for $0<\varepsilon\leq1$.
Since $|Dt|=|x|^{-1}$ and $|D^2t|\leq C|x|^{-2}$, we have $|D^2u-A|\leq C\varepsilon/(1+t)$.
Since the smallest eigenvalue of $A$ is $b$,
\[
(1-\eta)A\leq D^2u\leq(1+\eta)A,\quad \eta=\frac{C\varepsilon}{(1+t)b}.
\]
For small $\varepsilon$, $\sup_{t\geq0}\eta<1/2$ and $\eta=o(1/L)$ as $t\to\infty$.
Thus $D^{2}u>0$ away from the origin, and $|Du(x)|=O(|x|L)\to0$ as $x\to0$, so $u$ is convex on $B_1$.

Write $c_1=\binom{n-1}{k-1}$ and $c_2=\binom{n-1}{k}$.
Since $b^{k-1}=1/L$ and $b^k=o(1/L)$, homogeneity and monotonicity of $\sigma_k$ give, uniformly as $x\to0$,
\[
f(x)=\sigma_k(D^2u)=\sigma_k(A)+O(\eta)
=2c_1-c_1/L+c_2 b^k+O(\eta)=2c_1-c_1/L+o(1/L).
\]
In particular $f$ extends continuously by $f(0)=2c_1>0$, and $\omega_f(e^{-t})\geq c_1/(2L(t))$ for large $t$.
Since $\int_1^\infty dt/L(t)=\infty$, $f$ fails the Dini condition.

Near the origin $|D^2u|\asymp L\to\infty$.
For every $1<p<\infty$, $\int_{0}^{\infty}L(t)^{p}e^{-nt}\,dt<\infty$, so $D^{2}u\in L^{p}(B_{1})$ by polar integration.
The bound $|Du|=O(\rho L)$ on $\partial B_\rho$ lets us integrate by parts across the origin, so this is also the weak Hessian and \eqref{eqn4.3} gives $\mu_k[u]=f\,dx$.
On $\partial B_1$, $A=I$ and $A_t=0$ give $u=1/2$ and $u_{\nu}=-1$, so $(0,u-\bar u)$ and $u$ satisfy the stated Neumann and Robin conditions, respectively.
Theorem \ref{thm1.1} gives uniqueness among $k$-convex solutions in $C^{1}(\overline{B_1})$ in both cases.
\end{proof}

\section*{Acknowledgements}

The author is deeply grateful to Professors Dongsheng Li and Yu Yuan for their guidance and support.
AI tools were used as an aid in preliminary mathematical exploration and in refining the exposition.
All mathematical arguments were independently verified by the author, who takes full responsibility for the manuscript.

\enlargethispage{2\baselineskip}
\end{document}